\documentclass[11pt,a4paper]{article}
\usepackage[T1]{fontenc}
\usepackage{amsmath,amssymb,amsthm,mathtools}
\usepackage{newtxtext,newtxmath}
\usepackage[a4paper,margin=24mm]{geometry}
\usepackage{microtype,graphicx,booktabs,array}
\usepackage{xcolor}
\usepackage{tikz}
\usetikzlibrary{arrows.meta}
\definecolor{boundone}{HTML}{1F4E79}
\definecolor{boundtwo}{HTML}{D17A00}
\definecolor{boundthreea}{HTML}{008C95}
\definecolor{boundthreeb}{HTML}{AA4499}
\definecolor{boundthreec}{HTML}{669933}
\definecolor{boundreal}{HTML}{7040A0}
\definecolor{regionfill}{HTML}{EBF1F7}

\usepackage[hidelinks,pdfusetitle]{hyperref}
\hypersetup{pdftitle={Eigenvalue region for monotone stochastic matrices of order 4},pdfsubject={The exact eigenvalue region of monotone stochastic matrices of order four}}
\allowdisplaybreaks[1]
\newtheorem{theorem}{Theorem}[section]
\newtheorem{lemma}[theorem]{Lemma}
\newtheorem{proposition}[theorem]{Proposition}
\theoremstyle{definition}
\newtheorem{definition}[theorem]{Definition}
\theoremstyle{remark}

\makeatletter
\newenvironment{boundaryfigure}{\par\addvspace{\textfloatsep}\noindent
\begin{minipage}{\linewidth}\def\@captype{figure}\centering}
{\end{minipage}\par\addvspace{\textfloatsep}}
\makeatother
\newcommand{\one}{\mathbf 1}
\newcommand{\Qcal}{\mathcal B}
\newcommand{\Kcal}{\mathcal K}

\newcommand{\tr}{\operatorname{tr}}
\newcommand{\spec}{\operatorname{spec}}
\newcommand{\re}{\operatorname{Re}}

\newcommand{\pos}[1]{(#1)_{+}}
\newcommand{\ii}{\mathrm i}
\newcommand{\tstar}{\theta_*}
\newcommand{\zstar}{z_*}
\newcommand{\smallmat}[1]{\begin{pmatrix}#1\end{pmatrix}}
\title{Eigenvalue region for monotone stochastic matrices of order $4$}
\author{Brando Vagenende \and Brecht Verbeken \and Marie-Anne Guerry}
\date{}
\begin{document}
\maketitle
\vspace{-20pt}
\begin{center}\small
Data Analytics Laboratory, Vrije Universiteit Brussel, Belgium
\end{center}
\begin{abstract}
We completely determine the eigenvalue region for the $4\times4$ monotone stochastic
matrices by describing its boundary and using star-convexity about the origin. The eigenvalue region has straight boundary segments, quartic arcs, and three
further arcs in each half-plane resulting from a single optimization problem. The real eigenvalue region consists of the interval $[-1/\sqrt2,1]$, which is partly contained in the closure of the nonreal boundary. We use the
dominance matrix to reduce the problem to nonnegative matrices of order three.
We obtain a necessary and sufficient condition for a nonnegative matrix of order three to be a dominance matrix. This condition gives sharp bounds on the coefficients of its characteristic polynomial. This paper treats the zero-diagonal dominance matrices and the general dominance matrices separately and explains how the two cases cover the full eigenvalue region. For each boundary point realizing monotone stochastic matrices are presented.
\end{abstract}


\section{Introduction}\label{sec:intro}
The transition matrix of a Markov chain is a stochastic matrix that gathers the transition probabilities between the states. {A square matrix $M=(m_{ij})$ is called \emph{stochastic} if $m_{ij}\ge0$ and every row sums to one.} Knowledge about the eigenvalues of the transition matrix contributes to insights into convergence towards equilibrium and possible oscillations in the state probabilities. {We write $\spec(M)$ for the spectrum of $M$, the set of its eigenvalues. Every stochastic matrix has eigenvalue $1$, and all its eigenvalues have modulus at most one.} The classical eigenvalue region problem asks which complex numbers
can occur as eigenvalues of stochastic matrices of a fixed order. Karpelevich ~\cite{karpelevich} completely determined the eigenvalue region $\Theta_n$ for the full class of stochastic matrices of order $n$, of which recently a proof via invariant polygons is published in ~\cite{verbeken_ginis_2026}.

{A complementary question concerns the realization of complete
spectra by nonnegative matrices. Classical results of Loewy and
London~\cite{loewy_london} and recent work of Johnson and
Paparella~\cite{johnson_paparella} on Perron similarities illustrate
this inverse-eigenvalue problem.}

Depending on the context, transition matrices are subjected to additional restrictions so that they belong to a subclass of stochastic matrices. Previous work investigated, among others, eigenvalue regions for doubly stochastic matrices{~\cite{mashreghi_rivard}} and {spectral restrictions for} tridiagonal stochastic matrices{~\cite{tridiagonal2026}}.
{Mashreghi and Rivard gave a counterexample to the conjectured
description of the doubly stochastic eigenvalue region as a union of
regular polygons in order five. For tridiagonal stochastic matrices,
the spectrum is real, and Vagenende, Verbeken, and Guerry proved that
the second largest eigenvalue is nonnegative in order four.
Related questions also arise for other structured nonnegative matrices:
Kirkland~\cite{kirkland} obtained sharp bounds on the locations of the
non-Perron eigenvalues of Leslie matrices.}

We study stochastic monotonicity on the ordered state space $\{1,2,3,4\}$.
In the sense of Daley~\cite{daley}, each row of a monotone stochastic matrix
is stochastically dominated by the next row.
For a stochastic matrix $M$ of order four, put $F_i(k)=\sum_{j=1}^k m_{ij}$.
Here $F_i(k)$ is the probability of reaching a state at or below $k$ from $i$ in one step.
Then $M$ is monotone if
\[
 F_i(k)\ge F_{i+1}(k),\qquad 1\le i,k\le3.
\]
Equivalently, the probability of ending above any threshold is nondecreasing
in the starting state. This condition is natural when
the states have a fixed order. {Ordered-state Markov models arise,
for example, in studies of social mobility~\cite{conlisk} and credit
risk~\cite{jarrow}.}
{The algebraic structure of monotone stochastic matrices} has also been studied in connection with equal-input
Markov matrices~\cite{baake}.
{Guerry~\cite{guerry_roots} investigated the existence of
monotone matrix roots and spectral properties that arise in order three.}

Vagenende, Verbeken, and Guerry~\cite{regions} determined the eigenvalue
regions {for monotone stochastic matrices of orders $2$ and $3$}, and presented realizing matrices. They also used
the \emph{dominance matrix}, whose eigenvalues are those of the original monotone stochastic matrix
with one occurrence of $1$ removed, counted with algebraic multiplicity. In particular,
the eigenvalue region for order three is $[-1/2,1]$~\cite[Theorem~3.3]{regions}.
Their reduction theorem~\cite[Theorem~5.2]{regions} gives
{an inclusion of the eigenvalue region of the $4 \times 4$ monotone matrices in the eigenvalue region $\Theta_3$. This gives a useful outer bound,
but does not determine the eigenvalue region for order four.}

Let $\mathcal M_4$ denote the class of $4\times4$ monotone stochastic matrices. The present paper completely determines {the eigenvalue region of $\mathcal M_4$, denoted by $\Xi_4$,}.
Here,
\[
 \Xi_4=\{\lambda\in\mathbb C:\lambda\in\spec(M)
                   \text{ for some }M\in\mathcal M_4\}.
\]
Since these matrices are real, $\Xi_4$ is symmetric about the real axis.
{Order four} is the first order for which non-real eigenvalues occur. The boundary of the eigenvalue region consists of a straight segment, a short quartic
arc, and three arcs corresponding to the three branches of a sharp bound on the characteristic-polynomial coefficients, together with their
complex conjugates. The real eigenvalue region extends further to the left, down to
$-1/\sqrt2$. We give realizing matrices for every part of the boundary.

Two existing results form the starting point. We use the dominance matrix
as in~\cite[Section~2]{regions}, and the star-convexity theorem
of~\cite[Theorem~6]{star}. Our contribution is a necessary and sufficient condition for a
nonnegative matrix of order three to be \emph{feasible}, that is,
to be the dominance matrix of some $M\in\mathcal M_4$, together
with the resulting sharp bounds defining the boundary of the eigenvalue region and their realizations. All arguments below concern $4\times4$ monotone stochastic
matrices and their $3\times3$ dominance matrices.

The paper is organized as follows. Section~\ref{sec:dominance} develops
the dominance-matrix reduction and characterizes feasibility.
Section~\ref{sec:cycles} treats zero-diagonal dominance matrices.
Sections~\ref{sec:quartic} and~\ref{sec:left} derive bounds on the nonreal eigenvalues of general feasible dominance
matrices.
Section~\ref{sec:realization} constructs realizing monotone stochastic
matrices and determines the real eigenvalue interval.
Section~\ref{sec:region} assembles these results into the complete
eigenvalue region. Section~\ref{sec:discussion} discusses their
interpretation and further questions.
\par

\section{Dominance matrices and feasibility}\label{sec:dominance}
\subsection{Properties of the dominance matrix}
Following~\cite[Section~2]{regions}, we write $D(M)$ for the
\emph{dominance matrix} of $M$. For $M$ of order four, the dominance matrix $D(M)$ has order three
and its entries are given by
\begin{equation}\label{eq:dominance}
 D(M)_{jk}=F_j(k)-F_{j+1}(k),\qquad 1\le j,k\le3.
\end{equation}
The monotonicity property of $M$ can be expressed equivalently as $D(M) \geq 0$.

For the feasibility calculation, it is useful to express the relation between the monotone matrix $M$ and its dominance matrix $D(M)$ in matrix notation
with two fixed matrices:
\[
 T=\smallmat{1&-1&0&0\\0&1&-1&0\\0&0&1&-1},\qquad
 U=\smallmat{1&1&1\\0&1&1\\0&0&1\\0&0&0}.
\]
Multiplying on the left-hand side with $T$ takes adjacent differences and multiplying on the left-hand side with $U$ reconstructs four
coordinates from three differences with last coordinate zero. They satisfy
$T U=I_3$ and $UT=I_4-\one e_4^T$, {where $\one=(1,1,1,1)^T$ and} $e_4=(0,0,0,1)^T$ is the fourth standard basis vector
of $\mathbb R^4$. In our notation, the dominance matrix reduction described
in~\cite[Section~2]{regions} takes the form
\begin{equation}\label{eq:quotient}
 D(M)=T M U,\qquad T M=D(M)T,\qquad
 {\det(M-\lambda I_4)=(1-\lambda)\det(D(M)-\lambda I_3)}.
\end{equation}

\begin{lemma}\label{lem:spectral-reduction}
Let $M\in\mathcal M_4$. The eigenvalues of $D(M)$ are those
of $M$ with one occurrence of $1$ removed, counted with
algebraic multiplicities. For every $\lambda\ne1$, the map
\[
f_\lambda:\ker(M-\lambda I_4)\longrightarrow
\ker(D(M)-\lambda I_3),\qquad v\longmapsto T v,
\]
is a linear isomorphism.
\end{lemma}

\begin{proof}
The spectral statement follows from the factorization of the
characteristic polynomial of $M$ in~\eqref{eq:quotient}.

For $v\in\ker(M-\lambda I_4)$, the identity
$T M=D(M)T$ gives
\[
D(M)T v=T Mv=\lambda T v,
\]
so $f_\lambda$ is well defined.

To prove injectivity, suppose that
$f_\lambda(v)=T v=\mathbf0_3$, where $\mathbf0_n$
denotes the zero vector in $\mathbb C^n$.
Then $v_1=v_2=v_3=v_4$, so $v=c\one$ for some
$c\in\mathbb C$. Since $M\one=\one$, we obtain
$\lambda v=Mv=v$. As $\lambda\ne1$, this implies
$v=\mathbf0_4$. Thus $f_\lambda$ is injective.

To establish surjectivity, put $C=(M-I_4)U$. Then
$CT=M-I_4$ and $T C=D(M)-I_3$.
Flanders' result~\cite[Theorem~1]{flanders}, applied to
these products at the nonzero eigenvalue $\lambda-1$,
shows that the eigenspaces of $M$ and $D(M)$ have equal dimensions.
Hence $f_\lambda$ is also surjective.
\end{proof}

Writing $w=T v$, the reduced coordinates are
$w_j=v_j-v_{j+1}$ for $j=1,2,3$.
Thus, $w_1,w_2,w_3$ represent differences across the adjacent
state pairs $(1,2)$, $(2,3)$, and $(3,4)$, respectively.

\subsection{{Characterization of feasible dominance matrices}}
\begin{definition}
A nonnegative matrix $B$ of order three is called \emph{feasible}
if $B=D(M)$ for some $M\in\mathcal M_4$.
\end{definition} 
A necessary and sufficient condition for a nonnegative matrix
of order two to arise as a dominance matrix was obtained
in~\cite[Lemma~2.2]{regions}. We now derive the corresponding
condition for nonnegative matrices of order three.

\begin{proposition}\label{prop:lift}
For $B\ge0$, put $A=UBT$ and
\begin{equation}\label{eq:lift}
 \Phi(B)=-\sum_{j=1}^4\min_{1\le k\le4} A_{kj}.
\end{equation}
Then $B$ is feasible if and only if $\Phi(B)\le1$.
Moreover, every stochastic matrix with dominance matrix $B$ has the form
\begin{equation}\label{eq:alllifts}
 M=UBT+\one\alpha^T,\qquad \alpha^T\one=1.
\end{equation}
\end{proposition}
\begin{proof}
For a feasible nonnegative matrix $B$ with $B = D(M)$ and $M \in \mathcal M_4$, we have
$T M=BT$. Since $T U=I_3$,
\[
T(M-UBT)
=T M-(T U)BT
=BT-BT=\mathbf0_{3\times4},
\]
where $\mathbf0_{3\times4}$ denotes the $3\times4$ zero matrix.
Left multiplication by $T$ takes differences of successive
rows. Hence all rows of $M-UBT$ are equal, resulting
in~\eqref{eq:alllifts}.
Conversely, the matrix $M$ defined by~\eqref{eq:alllifts}
has row sums one and satisfies $T M U=B$. It is nonnegative if and only if
\[
 \alpha_j\ge-\min_k A_{kj}\qquad(1\le j\le4).
\]
The last row of $A$ is zero, so $\alpha^T$ is the last row of $M$
and all these lower bounds are nonnegative.
They can be chosen with sum one if and only if their sum $\Phi(B)$ is at
most one. The difference $1-\Phi(B)$ may be distributed among the four entries
of $\alpha$. Since $B\ge0$, the resulting stochastic matrix is monotone
by~\eqref{eq:dominance}.
\end{proof}

Let $\Qcal$ be the set of feasible dominance matrices. The set $\Qcal$ is compact and
convex, because it is the image of the compact convex set $\mathcal M_4$
for the map $M\mapsto T M U$. Furthermore, it contains the null matrix and $I_3$, as the image of matrices
with identical rows and the image of $I_4$, respectively. By~\eqref{eq:quotient},
every eigenvalue of a feasible $B$ has modulus at most one.

Write the nonnegative matrix $B$ entrywise as
\begin{equation}\label{eq:Bentries}
B=\smallmat{a&b&c\\d&e&f\\g&h&i}.
\end{equation}
{The entry $i=B_{33}$ is real, whereas in what follows, the upright
symbol $\ii$ denotes the imaginary unit, with $\ii^2=-1$.}
Taking the four column minima in~\eqref{eq:lift} gives
\begin{align}\label{eq:cost}
 \Phi(B)=c+f
 &+\max\{0,g-h,d+g-e-h,a+d+g-b-e-h\}\notag\\
 &+\max\{i,h,e+h-f,b+e+h-c-f\}.
\end{align}
The expression measures the minimum sum of the entries of $\alpha$ required for nonnegativity

\subsection{Helpful insights for the eigenvalue analysis}
We focus on three tools that simplify the subsequent eigenvalue
analysis: necessary bounds on the entries of feasible dominance
matrices, reversal of the state order, and normalization of the
entry budgets.

\subsubsection{Necessary conditions on the entries of $B$ via $\tilde{B}$}
To obtain necessary conditions on the entries of a feasible matrix $B$,
we use the auxiliary matrix
\[
 \widetilde B=\smallmat{0&b&c\\d&e&f\\g&h&0}.
\]
Setting these two diagonal entries to zero simplifies the feasibility calculation:
replacing $a$ and $i$ by zero in~\eqref{eq:cost} can only decrease $\Phi$,
so $\Phi(\widetilde B)\le\Phi(B)\le1$.
The resulting constraints on the unchanged entries are therefore
necessary for the original $B$ as well. In particular,
expression~\eqref{eq:cost} simplifies to
\begin{equation}\label{eq:budgets}
\begin{aligned}
\Phi(\widetilde B)
&=c+f+\max\{0,g-h,d+g-e-h\}
       +\max\{h,e+h-f,b+e+h-c-f\}\\
&=\max\{c+f,c+e,b+e\}+\max\{h,g+(d-e)_+\},
\end{aligned}
\end{equation}
where $(t)_+=\max\{t,0\}$. For every $B\in\Qcal$, we have
$\Phi(\widetilde B)\le\Phi(B)\le1$, so $\widetilde B$
is feasible by Proposition~\ref{prop:lift}.
In particular, we may choose the nonnegative entry budgets
\[
 u=\max\{c+f,c+e,b+e\},\qquad
 v=\max\{h,g+(d-e)_+\}.
\]
They satisfy $u+v=\Phi(\widetilde B)\le1$. Any larger budgets
whose sum is at most one are also allowed. These choices give
\begin{equation}\label{eq:uv}
 b,c\le u-e,\quad f\le u-c,\qquad
 g,h\le v,\quad d\le v+e-g.
\end{equation}
We call $u$ and $v$ budgets because they bound the indicated
combinations of matrix entries subject to the shared
constraint $u+v\le1$.
These inequalities hold for the entries of the original $B$, even when
$a$ and $i$ are positive. While setting $a=i=0$ establishes feasibility constraints, it makes no claim about preserving eigenvalues.

In particular,
\begin{equation}\label{eq:pairs}
 b+d,\ c+g,\ f+h,\ b+h,\ b+g,\ c+h\le1.
\end{equation}
Indeed, $b+d\le u-e+v+e-g\le1$, and the other bounds follow in a similar way. We will also use three bounds on the diagonal entries:
\begin{equation}\label{eq:loopbounds}
 1-a\ge g,\qquad 1-e\ge b+g,\qquad
 1-i\ge f+\pos{g-h}.
\end{equation}
The first inequality follows from $a+d+g=m_{11}-m_{41}\le1$. The second and third inequalities hold because \eqref{eq:cost} is at least $b+e+g$ and $f+i+(g-h)_+$.
\subsubsection{Reversal of the state order}

We record a reversal symmetry that will be used to assume
$u\ge v$ in the zero-diagonal case and to obtain corresponding
bounds by reversing the order.

Let
\[
P_3=\begin{pmatrix}
0&0&1\\
0&1&0\\
1&0&0
\end{pmatrix},
\qquad
P_4=\begin{pmatrix}
0&0&0&1\\
0&0&1&0\\
0&1&0&0\\
1&0&0&0
\end{pmatrix}
\]
be the reversal permutation matrices. Reversal of the three
coordinates, $B\mapsto P_3BP_3$, preserves feasibility since $P_3BP_3$ is the dominance matrix of the monotone stochastic matrix $P_4MP_4$, in case $B=D(M)$.

\subsubsection{Normalizing the entry budgets}\label{sec:budget-normalization}
Let $u,v$ be budgets satisfying~\eqref{eq:uv} and $u+v\le1$.
The unused amount $1-u-v$ can be added to either budget, or split
between them, without invalidating any inequality in~\eqref{eq:uv}.
Thus we may assume $u+v=1$. This only enlarges auxiliary upper bounds:
it changes neither $B$ nor its eigenvalues, and does not assert
that the matrix entries themselves attain the bounds.

We may also arrange $u\ge1/2$ when studying eigenvalues, using the
reversal from Section~2.4 if necessary. Indeed,~\eqref{eq:uv} gives
\[
 \max\{g+d,g+e,h+e\}\le v+e,\qquad
 \max\{b,c+(f-e)_+\}\le u-e.
\]
These are precisely valid budget bounds for $P_3BP_3$, whose entries
are $(i,h,g;f,e,d;c,b,a)$ row by row. Hence the reversed matrix
admits budgets $u'=v+e$ and $v'=u-e\ge0$, with $u'+v'=1$.
If $u<1/2$, then $u'=1-u+e>1/2$. Reversal preserves feasibility
and eigenvalues because it is a permutation similarity.
For a zero-diagonal matrix, $e=0$, so this operation simply exchanges
the budgets $u,v$. Consequently, after normalization and, if needed,
reversal, we may assume
\[
 u+v=1,\qquad u\ge v,\qquad \tfrac12\le u\le1.
\]
The endpoint $u=1/2$ remains included. This is the normalization
used in the proof of Lemma~\ref{lem:frontier}.

\section{The sharp bound for zero-diagonal dominance matrices}\label{sec:cycles}
For the nonnegative matrix $B$ written as
in~\eqref{eq:Bentries}, introduce
\begin{equation}\label{eq:cycles}
 {p(B)}=bd+cg+fh,\qquad {q(B)}=C_++C_-,\qquad C_+=bfg,\quad C_-=cdh.
\end{equation}
Thus ${p(B)}$ sums the products regarding the three two-cycles, and ${q(B)}$ sums the
products regarding the two three-cycles. For any matrix $N$ of order three, $p(N)$ and $q(N)$ denote
the same sums of cycle products evaluated at the entries
of $N$. For the matrix $B$, we use the abbreviations
$p=p(B)$ and $q=q(B)$. For $B\in\Qcal$, without the zero-diagonal assumption, write
\[
 {\det(B-zI_3)=-z^3+\tau z^2-\sigma z+\delta}.
\]
For any matrix $A$ of order three, let $e_2(A)$ denote
the sum of its principal minors of order two, that is,
{the negative of the coefficient of $z$ in $\det(A-zI_3)$}. Expansion gives
\begin{equation}\label{eq:coefficients}
 \tau= \tr(B)=a+e+i,\qquad \sigma=e_2(B)=ae+ai+ei-p,\qquad
 \delta={\det(B)=}aei+q-i\,bd-e\,cg-a\,fh.
\end{equation}
If $B$ has a nonreal conjugate pair $\lambda,\overline{\lambda}$
and a real eigenvalue $r$, put $x=\re(\lambda)$. Then
\begin{equation}\label{eq:spectralcoeff}
\tau=\tr(B)=r+2x,\qquad
\sigma=|\lambda|^2+2rx,\qquad
\delta=\det(B)=r|\lambda|^2.
\end{equation}
{Equations~\eqref{eq:coefficients} and~\eqref{eq:spectralcoeff}
express the same characteristic-polynomial coefficients in terms of the
matrix entries and the eigenvalues, respectively. This is the link used
below: feasibility constrains the entries, and comparison of these two
expressions converts those constraints into bounds on the eigenvalues.}
In particular, \emph{when all diagonal entries are zero}, the characteristic polynomial
is ${-z^3+pz+q}$.

\begin{figure}[htbp]
\centering
\begin{tikzpicture}[>=Stealth,scale=.9,every node/.style={font=\small},
 v/.style={circle,draw,minimum size=6mm,inner sep=0pt}]
\node[v] (1) at (0,1.4) {$1$};
\node[v] (2) at (3.8,1.4) {$2$};
\node[v] (3) at (1.9,-1.1) {$3$};
\draw[->] (1) to[bend left=17] node[above] {$b$} (2);
\draw[->] (2) to[bend left=17] node[below] {$d$} (1);
\draw[->] (2) to[bend left=17] node[right] {$f$} (3);
\draw[->] (3) to[bend left=17] node[left] {$h$} (2);
\draw[->] (3) to[bend left=17] node[left] {$g$} (1);
\draw[->] (1) to[bend left=17] node[right] {$c$} (3);
\end{tikzpicture}
\caption{{The three vertices of the dominance matrix. The loops with
weights $a,e,i$ are omitted. The two cycles of length $3$ have
products $bfg$ and $cdh$.}}
\label{fig:graph}
\end{figure}
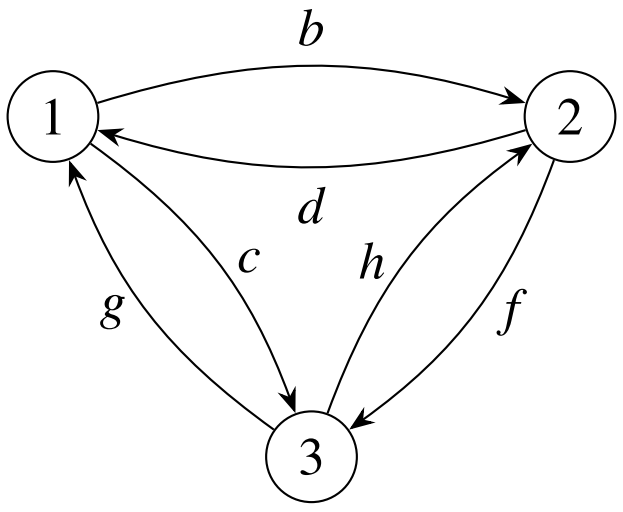

Figure~\ref{fig:graph} illustrates the cycle products in~\eqref{eq:cycles}.

{To state the sharp bound on these cycle products, define}
\begin{equation}\label{eq:Q}
 Q(p)=\max_{1/2\le u\le1}
 \min\{u^2(1-u),\,2u^2(1-u)-up\},\qquad 0\le p\le\tfrac12.
\end{equation}

\begin{lemma}\label{lem:frontier}
For a zero-diagonal $B\in\Qcal$, one has
\begin{equation}\label{eq:cyclebounds}
 0\le p(B)\le\tfrac12,\qquad q(B)\le Q(p(B)).
\end{equation} Every pair $(p,Q(p))$ with $0\le p\le1/2$ is  realized by a zero-diagonal matrix of $\mathcal{B}$.
The function $Q$ has the following three branches:
\begin{equation}\label{eq:Qbranches}
Q(p)=
\begin{cases}
4/27,
&0\le p\le\tfrac29,\\[3pt]
\widetilde u_p^{\,2}(1-\widetilde u_p),
&\tfrac29\le p\le\tfrac6{25},\\[3pt]
4\widehat u_p^{\,3}-2\widehat u_p^{\,2},
&\tfrac6{25}\le p\le\tfrac12,
\end{cases}
\end{equation}
where
\[
 \widetilde u_p=\frac{1+\sqrt{1-4p}}2
 \quad\left(\tfrac29\le p\le\tfrac6{25}\right),\qquad
 \widehat u_p=\frac{2+\sqrt{4-6p}}6
 \quad\left(\tfrac6{25}\le p\le\tfrac12\right).
\]

The function $Q$ is continuous and nonincreasing, with $Q(0)=4/27$ and $Q(1/2)=0$.

\end{lemma}
\begin{proof}
We first establish the bounds on $p$ and $q$.
According to Proposition~\ref{prop:lift} and~\eqref{eq:budgets},
a zero-diagonal matrix $B\in\Qcal$ satisfies
\[
\max\{b,c+f\}+\max\{h,d+g\}\le1.
\]
Using the budget normalization in Section~\ref{sec:budget-normalization} gives
\[
 u+v=1,\quad u\ge v,\qquad b,c+f\le u,\quad h,d+g\le v.
\]
Consequently,
\begin{equation}\label{eq:qbound}
p\le u(d+g)+vf\le2uv\le\tfrac12,\qquad
q\le u(fg+cd)\le u(c+f)(d+g)\le u^2v.
\end{equation}
We also have
\begin{equation}\label{eq:tradeoff}
q+up\le2u^2v.
\end{equation}
Indeed, with $c,d$ fixed, $q+up$ is nondecreasing in the other entries, and the bounds
$b\le u$, $h\le v$, $f\le u-c$, and $g\le v-d$ give
$q+up\le2u^2v+cv(d-u)\le2u^2v$, since $d\le v\le u$.

Since $u+v=1$, we have $v=1-u$.
The inequalities $u\ge v=1-u$ and $v\ge0$ imply
$1/2\le u\le1$.
Combining the two bounds on $q$ in~\eqref{eq:qbound}
and~\eqref{eq:tradeoff} gives $q\le Q(p)$,
with $Q$ defined in~\eqref{eq:Q}. This proves~\eqref{eq:cyclebounds}.

We next evaluate $Q(p)$ using the functions
\begin{equation}\label{eq:FG}
 F(u)=u^2(1-u),\qquad G_p(u)=2F(u)-up,
 \qquad \tfrac12\le u\le1.
\end{equation}
Then $Q(p)=\max_{1/2\le u\le1}\min\{F(u),G_p(u)\}$, and
$G_p(u)-F(u)=u\{u(1-u)-p\}$. We consider the three ranges in~\eqref{eq:Qbranches}.

For $0\le p\le2/9$, we have $F(2/3)=4/27\le G_p(2/3)$.
Since $F(u)\le4/27$ for all $u\in[1/2,1]$, it follows
that $Q(p)=4/27$, with the maximum realized at $u=2/3$.

For $2/9\le p\le6/25$, the functions $F(u)$ and $G_p(u)$ intersect at
$\widetilde u_p=(1+\sqrt{1-4p})/2\in[3/5,2/3]$.
On $[1/2,\widetilde u_p]$, we have $F(u)\le G_p(u)$, so their minimum
is $F(u)$, which is increasing there. On $[\widetilde u_p,1]$, we have
$G_p(u)\le F(u)$, so their minimum is $G_p(u)$.
At the intersection point,
$G'_p(\widetilde u_p)=\widetilde u_p(3-5\widetilde u_p)\le0$.
Since $G''_p(u)=4-12u<0$ on $[1/2,1]$, $G_p$ is nonincreasing
on $[\widetilde u_p,1]$. Thus the maximum is realized at
$u=\widetilde u_p$, and $Q(p)=\widetilde u_p^{\,2}(1-\widetilde u_p)$.

For $6/25\le p\le1/2$, the strictly concave function $G_p$ has its maximum on $[1/2,1]$
at $\widehat u_p=(2+\sqrt{4-6p})/6\in[1/2,3/5]$,
since $G'_p(u)=4u-6u^2-p$.
Using $p=4\widehat u_p-6\widehat u_p^{\,2}$ gives
\[
 G_p(\widehat u_p)-F(\widehat u_p)
 =\widehat u_p^{\,2}(5\widehat u_p-3)\le0.
\]
Thus $G_p(\widehat u_p)\le F(\widehat u_p)$, and
$\min\{F(u),G_p(u)\}\le G_p(u)\le G_p(\widehat u_p)$,
with equality at $u=\widehat u_p$. Hence
$Q(p)=G_p(\widehat u_p)=4\widehat u_p^{\,3}-2\widehat u_p^{\,2}$.
This proves~\eqref{eq:Qbranches}.

The branches coincide at their endpoints, so $Q$ is continuous.
For every fixed $u$ the minimum in~\eqref{eq:Q} is nonincreasing in $p$;
taking its maximum preserves this property.

Finally, to realize every pair $(p,Q(p))$ with $0\le p\le1/2$
by a zero-diagonal nonnegative matrix in $\Qcal$, introduce
\begin{equation}\label{eq:B0}
 B_0(u,g,h)=\smallmat{0&u&0\\1-u-g&0&u\\g&h&0},
 \qquad 0\le u\le1,\quad 0\le g,h\le1-u.
\end{equation}
We have $\Phi(B_0(u,g,h))=1$, and
${p(B_0(u,g,h))}=u(1-u-g+h)$, ${q(B_0(u,g,h))}=u^2g$. The following choices realize all three branches:
\[
 \begin{array}{c|ccc}
 &u&g&h\\ \hline
 0\le p\le2/9&2/3&1/3&3p/2\\
 2/9\le p\le6/25&\widetilde u_p&1-\widetilde u_p&1-\widetilde u_p\\
 6/25\le p\le1/2&\widehat u_p&4\widehat u_p-2&1-\widehat u_p
 \end{array}
\]
Here $\widetilde u_p$ and $\widehat u_p$ are as defined in Lemma~\ref{lem:frontier}.
\end{proof}

We now consider the nonreal eigenvalues of zero-diagonal
dominance matrices. For the contribution of the constraint $q \leq Q(p)$ to determine the boundary of the eigenvalue region, suppose a zero-diagonal $B \in \mathcal{B}$ has eigenvalues $r,\lambda,\bar\lambda$, where
$\lambda=x+\ii y$ and $y>0$. Its trace is zero, so $r=-2x$.
Comparing the expressions for the coefficients
in~\eqref{eq:coefficients} and~\eqref{eq:spectralcoeff} gives
\begin{equation}\label{eq:zeroparameters}
 {p(B)}=3x^2-y^2,\qquad {q(B)}=-2x(x^2+y^2).
\end{equation}

The sharp constraint $q\le Q(p)$ in~\eqref{eq:cyclebounds}
therefore bounds $\lambda$ and contributes to the boundary of the eigenvalue region. The calculation in this section applies to zero-diagonal
$B\in\Qcal$. Section~\ref{sec:left} establishes the corresponding
bound for the eigenvalues of arbitrary feasible $B$, yielding
the three boundary arcs in the upper half-plane corresponding
to the branches of $Q$.

\section{General diagonal entries: the quartic and linear boundary}\label{sec:quartic}
In this section we consider feasible matrices $B \in \mathcal{B}$ without any restriction on the diagonal entries. For a nonreal eigenvalue
$\lambda=x+\ii y$, $y>0$, the other eigenvalues of $B$ are
$\bar\lambda$ and a positive Perron root $r\le1$. {We use the two expressions for the coefficients in
\eqref{eq:coefficients} and~\eqref{eq:spectralcoeff} to derive bounds for $\lambda$.}

\subsection{\texorpdfstring{{Determinant bounds for $B$ and a scalar shift of $B$}}{Determinant bounds for B and a scalar shift of B}}

{We first bound $\det(B)$ when $\sigma\le0$
in Lemma~\ref{lem:unshifted}, and then bound the determinant of
a suitable scalar shift of $B$ in Lemma~\ref{lem:shift}.}

\begin{lemma}\label{lem:unshifted}
Every $B\in\Qcal$ satisfies
\begin{equation}\label{eq:unshifted}
{q(B)}\le\frac4{27},\qquad
\sigma\le0\ \Longrightarrow\ {\det(B)}\le\frac4{27}.
\end{equation}
\end{lemma}

\begin{proof}
{We first show that $q(B)\le4/27$. By~\eqref{eq:uv},}
\[
q\le(u-e)(u-c)g+cv(v+e-g).
\]
On $0\le c\le u-e$, $0\le g\le v$, the right-hand side is linear
in both $c$ and $g$ separately, so its maximum is realized at an extreme point of the convex set
$[0,u-e]\times[0,v]$.
At $(c,g)=(0,v),(u-e,0),(u-e,v)$, the nonzero corner values are
$u(u-e)v$, $(u-e)v(v+e)$, and $2e(u-e)v$, respectively.
Writing $w=u-e$, we have $w+e+v\le1$.
The first two are at most $v(1-v)^2$ and $w(1-w)^2$,
respectively, and hence at most $4/27$.
The arithmetic--geometric mean inequality bounds the third
by $2/27$.

If $\sigma\le0$, then $p\ge ae+ai+ei$. Therefore
\[
i\,bd+e\,cg+a\,fh
\ge\min\{a,e,i\}p
\ge aei.
\]
Together with~\eqref{eq:coefficients}, this gives
${\det(B)}\le q\le4/27$.
\end{proof}

For the linear boundary, we also need a determinant bound
for a shifted matrix. We write $B_\mu=B-\mu I_3$, with $\mu\in\mathbb R$,
for a \emph{scalar shift} of $B$. Then, $\lambda$ is an eigenvalue of $B$ if and only if $\lambda - \mu$ is an eigenvalue of the shifted matrix $B_\mu$.

We choose $\mu$ so that $e_2(B_\mu)=0$.
This removes the linear term from the characteristic
polynomial of the shifted matrix and simplifies the spectral
relations used below to derive the linear boundary.

The shifted matrix is an auxiliary matrix and does not need to
be nonnegative or feasible. All feasibility restrictions
in the proof below apply to the original matrix $B$.

\begin{lemma}\label{lem:shift}
Let $B\in\Qcal$ have a nonreal eigenvalue, and let $r$
denote its Perron root. Put
\begin{equation}\label{eq:shift}
\mu=\frac{\tau-\sqrt{\tau^2-3\sigma}}3,
\end{equation}
where $\tau=\tr(B)$ and $\sigma=e_2(B)$.
Then $\mu<r\le1$, $e_2(B_\mu)=0$,
$\tr(B_\mu)\ge0$, and
\begin{equation}\label{eq:shiftbound}
\det(B_\mu)\le\frac4{27}(1-\mu)^3.
\end{equation}
\end{lemma}

\begin{proof}
The radicand is
\[
\begin{aligned}
\tau^2-3\sigma
&=a^2+e^2+i^2-ae-ai-ei+3p(B)\\
&=\frac12\bigl((a-e)^2+(a-i)^2+(e-i)^2\bigr)
  +3p(B)\ge0,
\end{aligned}
\]
since $p(B)=bd+cg+fh\ge0$ for $B\ge0$.
Since $e_2(B_\mu)=\sigma-2\tau\mu+3\mu^2$, our choice for $\mu$ makes
it zero, while $\tr(B_\mu)=\sqrt{\tau^2-3\sigma}\ge0$.
By~\eqref{eq:spectralcoeff},
\[
 r-\mu=\frac{2(r-x)+\sqrt{(r-x)^2-3y^2}}3>0.
\]
Here $r\ge|\lambda|>x$. Since $r\le1$, we obtain $\mu<r\le1$.

Form a real symmetric matrix $S$ by retaining the
diagonal of $B_\mu$ and replacing each off-diagonal pair by
$S_{jk}=S_{kj}=\sqrt{B_{jk}B_{kj}}$.
This preserves the trace and $e_2(S)=e_2(B_\mu)$. If $s_1,s_2,s_3$ are the eigenvalues
of $S$, then $\tr S=\tr(B_\mu)\ge0$ and $e_2(S)=0$ give
$\sum_j s_j^2=(\tr S)^2$. Hence $s_j\le\tr S$ and
\[
 3\det S=\sum_j s_j^3-(\tr S)^3
          \le (\tr S)\sum_j s_j^2-(\tr S)^3=0.
\]
Only the products $C_+=bfg$ and $C_-=cdh$ change in the determinant under this symmetrization, so
\begin{equation}\label{eq:imbalance}
 \det B_\mu\le\det B_\mu-\det S
       =(\sqrt{C_+}-\sqrt{C_-})^2\le\max\{C_+,C_-\}.
\end{equation}
To bound the cycle products in~\eqref{eq:imbalance}, we next prove the two entry bounds
\begin{equation}\label{eq:scaledcycle}
 {1-\mu}\ge g+\sqrt{bf},\qquad {1-\mu}\ge c+\sqrt{dh}.
\end{equation}
Define, for $x_1,x_2,x_3\in\mathbb R$ and $P\ge0$,
\[
H(x_1,x_2,x_3,P)=\frac{x_1+x_2+x_3+
\sqrt{x_1^2+x_2^2+x_3^2-x_1x_2-x_1x_3-x_2x_3+3P}}3.
\]
That is a nondecreasing function in all its four variables.
For the first variable $x_1$, the nonnegativity of
$\frac{\partial H}{\partial x_1}$ follows from
\[
\begin{aligned}
&4(x_1^2+x_2^2+x_3^2-x_1x_2-x_1x_3-x_2x_3+3P)
 -(2x_1-x_2-x_3)^2\\
&\qquad=3(x_2-x_3)^2+12P\ge0;
\end{aligned}
\]
in a similar way, $\frac{\partial H}{\partial x_2}\ge0$
and $\frac{\partial H}{\partial x_3}\ge0$, and continuity
covers a zero-radicand.
Also $H(x_1-t,x_2-t,x_3-t,P)=H(x_1,x_2,x_3,P)-t$.

By~\eqref{eq:shift}, ${1-\mu}=H(1-a,1-e,1-i,{p(B)})$.
Put $\eta=\min\{g,h\}$ and $s_1=b+f$.
Using~\eqref{eq:loopbounds} and ${p(B)}\ge f\eta$, monotonicity gives
\[
 {1-\mu}-g\ge H(0,b,f-\eta,f\eta)
 =\frac{s_1-\eta+\sqrt{s_1^2-3bf+s_1\eta+\eta^2}}3
 \ge\sqrt{bf}.
\]
For the last step, $s_1\ge2\sqrt{bf}$ and
\[
 s_1^2-3bf+s_1\eta+\eta^2-(\sqrt{bf}+\eta)^2
 =(b-f)^2+(b+f-2\sqrt{bf})\eta\ge0.
\]
Order reversal gives the other bound in~\eqref{eq:scaledcycle}.
It follows that
\[
 C_+=gbf\le g({1-\mu}-g)^2\le\frac4{27}{(1-\mu)^3},
 \qquad C_-=cdh\le c({1-\mu}-c)^2\le\frac4{27}{(1-\mu)^3}.
\]
Combining these inequalities with~\eqref{eq:imbalance} proves the lemma.
\end{proof}

The shift makes the coefficient ${-e_2(B_\mu)}$ of $z$ in
${\det(B_\mu-zI_3)}$ zero, where $B_\mu=B-\mu I_3$.
The diagonal entries of $B_\mu$ need not vanish, and $B_\mu$ need
not be nonnegative or feasible. All feasibility bounds
in the proof concern the original $B$.

\subsection{From the determinant bounds to the boundary of the eigenvalue region}

\begin{lemma}\label{lem:quartic}
Put $\tstar=\arccos\!\left(-\frac1{2\sqrt2}\right)$.
Every feasible nonreal eigenvalue $\lambda=x+\ii y$,
$y>0$, satisfies
\begin{equation}\label{eq:line}
x+\sqrt7\,y\le1.
\end{equation}
For $\tstar\le\arg\lambda\le2\pi/3$, it also satisfies
\begin{equation}\label{eq:quartic}
|\lambda|^4\le-\frac8{27}x.
\end{equation}
\end{lemma}

\begin{proof}
For $\mu$ as defined in~\eqref{eq:shift}, let
$\zeta=(\lambda-\mu)/(1-\mu)=\xi+\ii\nu$ and
$r_*=(r-\mu)/(1-\mu)$.
By Lemma~\ref{lem:shift}, we have $\mu<r\le1$,
so $r_*>0$.
Since $e_2(B_\mu)=0$, the same lemma gives
\begin{equation}\label{eq:normalized}
|\zeta|^2+2r_*\xi=0,\qquad
r_*|\zeta|^2\le4/27.
\end{equation}

Thus $\xi<0$ and $|\zeta|^4=-2\xi r_*|\zeta|^2\le-8\xi/27$.
Since $r_*+2\xi=\tr(B_\mu)/{(1-\mu)}\ge0$, we have
$r_*\ge-2\xi$; therefore
\[
 (-2\xi)^3\le(-2\xi)r_*^2=r_*|\zeta|^2\le4/27,
 \qquad \xi\ge-{\frac{\sqrt[3]{4}}6}.
\]

Consider the set
\[
 \Kcal=\{\xi+\ii\nu:(\xi^2+\nu^2)^2+8\xi/27\le0\}.
\]
The set $\Kcal$ is convex as it is defined by the convex function
$\|(\xi,\nu)\|^4$ plus a linear term. At $\zstar=(-1+\ii\sqrt7)/6$, its gradient is $\frac{4}{27}(1,\sqrt7)$. Hence its supporting line there is
$\xi+\sqrt7\nu=1$, and every point of $\Kcal$ satisfies
$\xi+\sqrt7\nu\le1$.
Since ${\lambda=\mu+(1-\mu)\zeta}$ and ${\mu<1}$,
$x+\sqrt7 y=\mu+(1-\mu)(\xi+\sqrt7\nu)\le1$, proving \eqref{eq:line}.

To prove the quartic bound for the original $\lambda$, first suppose
$\sigma\le0$. Set $r_0=-2x>0$.
Then $\sigma=|\lambda|^2-r_0r\le0$ and $\delta=r|\lambda|^2$.
By~\eqref{eq:unshifted},
\[
 |\lambda|^4\le r_0r|\lambda|^2=r_0\delta\le4r_0/27=-8x/27.
\]

Now suppose $\sigma>0$. Formula~\eqref{eq:shift} gives $\mu\ge0$,
so ${0\le\mu<1}$. Thus $\lambda$ lies in the convex hull of $1$ and
\[
 \Kcal_+=\Kcal\cap\{\xi\ge-{\frac{\sqrt[3]{4}}6},\ \nu\ge0\}.
\]
The upper edge of $\Kcal_+$ is the concave function
\[
 h(\xi)=\sqrt{\sqrt{-8\xi/27}-\xi^2},
 \qquad -{\frac{\sqrt[3]{4}}6}\le\xi\le0.
\]
Its tangent at $\xi=\operatorname{Re}\zstar=-1/6$
passes through $1$ and has slope $-1/\sqrt7$. The function equal to $h$ on $[-{\frac{\sqrt[3]{4}}6},-1/6]$ and to its tangent line on $[-1/6,1]$ is concave, since the values and slopes agree at $\xi=-1/6$. The set between this graph and the real axis is convex and contains
$\Kcal_+$ and $1$. Conversely, its curved part belongs to $\Kcal_+$
and its straight part joins two points in the hull. It is therefore
the upper edge of that hull.
The curved part runs from
${\frac{\sqrt[3]{4}}6}(-1+\ii\sqrt3)$ to $\zstar$, at angles $2\pi/3$ and
$\tstar$. The segment from $\zstar$ to $1$ covers the remaining
angles down to zero. This proves~\eqref{eq:quartic} for
$\tstar\le\arg\lambda\le2\pi/3$.
\end{proof}

The upper straight segment and quartic arc meet at the
intersection point
\[
\zstar=\frac{-1+\ii\sqrt7}{6},\qquad
\arg\zstar=\tstar.
\]
These values follow from $x+\sqrt7y=1$ and
$(x^2+y^2)^2=-8x/27$, the equalities corresponding
to~\eqref{eq:line} and~\eqref{eq:quartic}.

Figure~\ref{fig:linequartic} shows the two boundary pieces
of the eigenvalue region corresponding to the bounds
established in Lemma~\ref{lem:quartic}, together with
their intersection point $\zstar$.
The real part $-\sqrt[3]{4}/6$ also marks the cutoff used for $\Kcal_+$ in the proof. Realizing matrices are given in Section~\ref{sec:realization}.

\begin{boundaryfigure}
\centering
\resizebox{\textwidth}{!}{\begin{tikzpicture}[x=8.2cm,y=8.2cm,>=Latex,font=\small]
\draw[->,gray] (-.40,0)--(1.09,0);\node[anchor=west] at (1.105,0) {$\operatorname{Re}\lambda$};
\draw[->,gray] (0,-.018)--(0,.565) node[above,black] {$\operatorname{Im}\lambda$};
\draw[densely dashed,gray!65] (0.00000000,0.00000000) -- (-0.16666667,0.44095855);
\draw[densely dashed,gray!65] (0.00000000,0.00000000) -- (-0.26456684,0.45824321);
\draw[densely dotted,gray!65] (-0.26456684,0.00000000) -- (-0.26456684,0.45824321);
\draw[gray] (-.26456684,-.007)--(-.26456684,.007);\node[below,font=\scriptsize] at (-.26456684,-.010) {$-\sqrt[3]{4}/6$};
\draw[densely dotted,gray!65]
  ({-1/6},0)--({-1/6},{sqrt(7)/6});
\draw[gray]
  ({-1/6},-.007)--({-1/6},.007);
\node[below,font=\scriptsize]
  at ({-1/6},-.010) {$-1/6$};
\draw[color=boundone,line width=1.15pt,line cap=round,line join=round] plot coordinates {
(1.00000000,0.00000000)
(0.99217002,0.00295945)
(0.98434004,0.00591891)
(0.97651007,0.00887836)
(0.96868009,0.01183781)
(0.96085011,0.01479727)
(0.95302013,0.01775672)
(0.94519016,0.02071617)
(0.93736018,0.02367563)
(0.92953020,0.02663508)
(0.92170022,0.02959453)
(0.91387025,0.03255399)
(0.90604027,0.03551344)
(0.89821029,0.03847289)
(0.89038031,0.04143235)
(0.88255034,0.04439180)
(0.87472036,0.04735125)
(0.86689038,0.05031071)
(0.85906040,0.05327016)
(0.85123043,0.05622961)
(0.84340045,0.05918907)
(0.83557047,0.06214852)
(0.82774049,0.06510797)
(0.81991051,0.06806743)
(0.81208054,0.07102688)
(0.80425056,0.07398633)
(0.79642058,0.07694579)
(0.78859060,0.07990524)
(0.78076063,0.08286469)
(0.77293065,0.08582415)
(0.76510067,0.08878360)
(0.75727069,0.09174305)
(0.74944072,0.09470251)
(0.74161074,0.09766196)
(0.73378076,0.10062141)
(0.72595078,0.10358087)
(0.71812081,0.10654032)
(0.71029083,0.10949977)
(0.70246085,0.11245923)
(0.69463087,0.11541868)
(0.68680089,0.11837813)
(0.67897092,0.12133759)
(0.67114094,0.12429704)
(0.66331096,0.12725649)
(0.65548098,0.13021595)
(0.64765101,0.13317540)
(0.63982103,0.13613485)
(0.63199105,0.13909431)
(0.62416107,0.14205376)
(0.61633110,0.14501322)
(0.60850112,0.14797267)
(0.60067114,0.15093212)
(0.59284116,0.15389158)
(0.58501119,0.15685103)
(0.57718121,0.15981048)
(0.56935123,0.16276994)
(0.56152125,0.16572939)
(0.55369128,0.16868884)
(0.54586130,0.17164830)
(0.53803132,0.17460775)
(0.53020134,0.17756720)
(0.52237136,0.18052666)
(0.51454139,0.18348611)
(0.50671141,0.18644556)
(0.49888143,0.18940502)
(0.49105145,0.19236447)
(0.48322148,0.19532392)
(0.47539150,0.19828338)
(0.46756152,0.20124283)
(0.45973154,0.20420228)
(0.45190157,0.20716174)
(0.44407159,0.21012119)
(0.43624161,0.21308064)
(0.42841163,0.21604010)
(0.42058166,0.21899955)
(0.41275168,0.22195900)
(0.40492170,0.22491846)
(0.39709172,0.22787791)
(0.38926174,0.23083736)
(0.38143177,0.23379682)
(0.37360179,0.23675627)
(0.36577181,0.23971572)
(0.35794183,0.24267518)
(0.35011186,0.24563463)
(0.34228188,0.24859408)
(0.33445190,0.25155354)
(0.32662192,0.25451299)
(0.31879195,0.25747244)
(0.31096197,0.26043190)
(0.30313199,0.26339135)
(0.29530201,0.26635080)
(0.28747204,0.26931026)
(0.27964206,0.27226971)
(0.27181208,0.27522916)
(0.26398210,0.27818862)
(0.25615213,0.28114807)
(0.24832215,0.28410752)
(0.24049217,0.28706698)
(0.23266219,0.29002643)
(0.22483221,0.29298588)
(0.21700224,0.29594534)
(0.20917226,0.29890479)
(0.20134228,0.30186424)
(0.19351230,0.30482370)
(0.18568233,0.30778315)
(0.17785235,0.31074260)
(0.17002237,0.31370206)
(0.16219239,0.31666151)
(0.15436242,0.31962096)
(0.14653244,0.32258042)
(0.13870246,0.32553987)
(0.13087248,0.32849932)
(0.12304251,0.33145878)
(0.11521253,0.33441823)
(0.10738255,0.33737768)
(0.09955257,0.34033714)
(0.09172260,0.34329659)
(0.08389262,0.34625604)
(0.07606264,0.34921550)
(0.06823266,0.35217495)
(0.06040268,0.35513440)
(0.05257271,0.35809386)
(0.04474273,0.36105331)
(0.03691275,0.36401276)
(0.02908277,0.36697222)
(0.02125280,0.36993167)
(0.01342282,0.37289112)
(0.00559284,0.37585058)
(-0.00223714,0.37881003)
(-0.01006711,0.38176948)
(-0.01789709,0.38472894)
(-0.02572707,0.38768839)
(-0.03355705,0.39064784)
(-0.04138702,0.39360730)
(-0.04921700,0.39656675)
(-0.05704698,0.39952620)
(-0.06487696,0.40248566)
(-0.07270694,0.40544511)
(-0.08053691,0.40840456)
(-0.08836689,0.41136402)
(-0.09619687,0.41432347)
(-0.10402685,0.41728292)
(-0.11185682,0.42024238)
(-0.11968680,0.42320183)
(-0.12751678,0.42616129)
(-0.13534676,0.42912074)
(-0.14317673,0.43208019)
(-0.15100671,0.43503965)
(-0.15883669,0.43799910)
(-0.16666667,0.44095855)
};
\draw[color=boundtwo,line width=1.15pt,line cap=round,line join=round] plot coordinates {
(-0.16666667,0.44095855)
(-0.16726672,0.44118448)
(-0.16786707,0.44140877)
(-0.16846773,0.44163144)
(-0.16906869,0.44185249)
(-0.16966995,0.44207192)
(-0.17027151,0.44228973)
(-0.17087336,0.44250594)
(-0.17147551,0.44272053)
(-0.17207794,0.44293352)
(-0.17268067,0.44314491)
(-0.17328368,0.44335470)
(-0.17388698,0.44356290)
(-0.17449055,0.44376951)
(-0.17509441,0.44397453)
(-0.17569855,0.44417796)
(-0.17630296,0.44437981)
(-0.17690765,0.44458009)
(-0.17751260,0.44477878)
(-0.17811783,0.44497591)
(-0.17872332,0.44517147)
(-0.17932908,0.44536546)
(-0.17993510,0.44555789)
(-0.18054138,0.44574876)
(-0.18114792,0.44593807)
(-0.18175472,0.44612583)
(-0.18236177,0.44631203)
(-0.18296908,0.44649669)
(-0.18357663,0.44667981)
(-0.18418443,0.44686138)
(-0.18479248,0.44704142)
(-0.18540077,0.44721991)
(-0.18600930,0.44739688)
(-0.18661808,0.44757231)
(-0.18722709,0.44774622)
(-0.18783633,0.44791860)
(-0.18844581,0.44808947)
(-0.18905552,0.44825881)
(-0.18966546,0.44842663)
(-0.19027563,0.44859294)
(-0.19088603,0.44875774)
(-0.19149664,0.44892104)
(-0.19210748,0.44908282)
(-0.19271853,0.44924311)
(-0.19332981,0.44940189)
(-0.19394130,0.44955918)
(-0.19455300,0.44971497)
(-0.19516491,0.44986927)
(-0.19577703,0.45002208)
(-0.19638936,0.45017340)
(-0.19700189,0.45032324)
(-0.19761463,0.45047160)
(-0.19822756,0.45061848)
(-0.19884070,0.45076387)
(-0.19945403,0.45090780)
(-0.20006756,0.45105025)
(-0.20068128,0.45119124)
(-0.20129519,0.45133075)
(-0.20190929,0.45146881)
(-0.20252358,0.45160540)
(-0.20313805,0.45174053)
(-0.20375270,0.45187420)
(-0.20436753,0.45200642)
(-0.20498255,0.45213718)
(-0.20559774,0.45226650)
(-0.20621310,0.45239436)
(-0.20682864,0.45252078)
(-0.20744435,0.45264576)
(-0.20806023,0.45276930)
(-0.20867628,0.45289140)
(-0.20929249,0.45301206)
(-0.20990886,0.45313128)
(-0.21052540,0.45324908)
(-0.21114209,0.45336545)
(-0.21175894,0.45348038)
(-0.21237595,0.45359390)
(-0.21299311,0.45370599)
(-0.21361042,0.45381665)
(-0.21422788,0.45392590)
(-0.21484549,0.45403374)
(-0.21546325,0.45414015)
(-0.21608115,0.45424516)
(-0.21669919,0.45434876)
(-0.21731737,0.45445095)
(-0.21793569,0.45455173)
(-0.21855414,0.45465111)
(-0.21917273,0.45474908)
(-0.21979145,0.45484566)
(-0.22041031,0.45494084)
(-0.22102929,0.45503462)
(-0.22164839,0.45512701)
(-0.22226762,0.45521801)
(-0.22288698,0.45530762)
(-0.22350646,0.45539584)
(-0.22412605,0.45548267)
(-0.22474576,0.45556812)
(-0.22536559,0.45565219)
(-0.22598553,0.45573488)
(-0.22660558,0.45581620)
(-0.22722574,0.45589613)
(-0.22784601,0.45597470)
(-0.22846639,0.45605189)
(-0.22908687,0.45612771)
(-0.22970745,0.45620216)
(-0.23032813,0.45627525)
(-0.23094892,0.45634697)
(-0.23156979,0.45641733)
(-0.23219077,0.45648633)
(-0.23281183,0.45655398)
(-0.23343299,0.45662026)
(-0.23405423,0.45668519)
(-0.23467557,0.45674877)
(-0.23529698,0.45681099)
(-0.23591849,0.45687187)
(-0.23654007,0.45693140)
(-0.23716174,0.45698958)
(-0.23778348,0.45704642)
(-0.23840530,0.45710191)
(-0.23902719,0.45715607)
(-0.23964916,0.45720888)
(-0.24027119,0.45726036)
(-0.24089330,0.45731051)
(-0.24151547,0.45735932)
(-0.24213771,0.45740680)
(-0.24276002,0.45745295)
(-0.24338238,0.45749777)
(-0.24400481,0.45754126)
(-0.24462729,0.45758343)
(-0.24524983,0.45762428)
(-0.24587242,0.45766381)
(-0.24649507,0.45770201)
(-0.24711777,0.45773890)
(-0.24774052,0.45777447)
(-0.24836331,0.45780873)
(-0.24898615,0.45784167)
(-0.24960904,0.45787330)
(-0.25023196,0.45790362)
(-0.25085493,0.45793264)
(-0.25147794,0.45796034)
(-0.25210098,0.45798675)
(-0.25272406,0.45801184)
(-0.25334717,0.45803564)
(-0.25397031,0.45805814)
(-0.25459348,0.45807934)
(-0.25521668,0.45809924)
(-0.25583991,0.45811785)
(-0.25646316,0.45813516)
(-0.25708643,0.45815118)
(-0.25770973,0.45816591)
(-0.25833304,0.45817935)
(-0.25895637,0.45819151)
(-0.25957972,0.45820237)
(-0.26020308,0.45821196)
(-0.26082645,0.45822026)
(-0.26144983,0.45822728)
(-0.26207322,0.45823302)
(-0.26269662,0.45823748)
(-0.26332003,0.45824067)
(-0.26394343,0.45824258)
(-0.26456684,0.45824321)
};
\fill[black] (1.00000000,0.00000000) circle[radius=1.2pt];
\fill[black] (-0.16666667,0.44095855) circle[radius=1.2pt];
\fill[black] (-0.26456684,0.45824321) circle[radius=1.2pt];
\draw[color=gray,line width=.45pt,line cap=round,line join=round] plot coordinates {
(0.11500000,0.00000000)
(0.11495492,0.00321985)
(0.11481970,0.00643718)
(0.11459445,0.00964946)
(0.11427935,0.01285417)
(0.11387465,0.01604881)
(0.11338066,0.01923086)
(0.11279777,0.02239783)
(0.11212644,0.02554724)
(0.11136719,0.02867662)
(0.11052062,0.03178352)
(0.10958740,0.03486549)
(0.10856824,0.03792013)
(0.10746397,0.04094503)
(0.10627543,0.04393783)
(0.10500356,0.04689618)
(0.10364936,0.04981776)
(0.10221390,0.05270028)
(0.10069828,0.05554148)
(0.09910372,0.05833912)
(0.09743144,0.06109103)
(0.09568278,0.06379503)
(0.09385909,0.06644902)
(0.09196180,0.06905090)
(0.08999241,0.07159864)
(0.08795246,0.07409024)
(0.08584355,0.07652375)
(0.08366733,0.07889726)
(0.08142551,0.08120891)
(0.07911984,0.08345688)
(0.07675214,0.08563941)
(0.07432426,0.08775480)
(0.07183810,0.08980138)
(0.06929561,0.09177755)
(0.06669879,0.09368176)
(0.06404967,0.09551251)
(0.06135034,0.09726837)
(0.05860290,0.09894797)
(0.05580951,0.10054998)
(0.05297236,0.10207316)
(0.05009367,0.10351630)
(0.04717571,0.10487827)
(0.04422076,0.10615802)
(0.04123114,0.10735452)
(0.03820918,0.10846685)
(0.03515727,0.10949414)
(0.03207780,0.11043557)
(0.02897317,0.11129041)
(0.02584582,0.11205799)
(0.02269821,0.11273771)
(0.01953280,0.11332903)
(0.01635207,0.11383150)
(0.01315853,0.11424471)
(0.00995467,0.11456834)
(0.00674300,0.11480214)
(0.00352604,0.11494593)
(0.00030632,0.11499959)
(-0.00291364,0.11496308)
(-0.00613131,0.11483644)
(-0.00934418,0.11461975)
(-0.01254972,0.11431319)
(-0.01574543,0.11391699)
(-0.01892878,0.11343148)
(-0.02209730,0.11285703)
(-0.02524848,0.11219409)
(-0.02837988,0.11144318)
(-0.03148901,0.11060489)
(-0.03457346,0.10967988)
(-0.03763080,0.10866887)
(-0.04065864,0.10757265)
};
\node[below] at (1,-.005) {$1$};\node[below right] at (0,0) {$0$};
\node at (.075,.127) {$\theta_*$};
\node[anchor=west,fill=white,inner sep=1pt] at (-.12,.490) {$z_*$};
\draw[gray] (-.14,.481)--(-.16666667,.44095855);
\node[anchor=east] at (-.294,.497) {$\theta=2\pi/3$};
\draw[gray] (-.292,.482)--(-.26456684,.45824321);
\node[rotate=-60,fill=white,inner sep=.6pt,font=\scriptsize] at (-.160,.248) {$|\lambda|=\sqrt[3]{4}/3$};
\begin{scope}[shift={(.42,.365)},scale=4]
\fill[white] (0,0) rectangle (.15,.04);
\begin{scope}\clip (0,0) rectangle (.15,.04);
\draw[color=boundtwo,line width=.8pt,line cap=round,line join=round] plot coordinates {
(0.12333333,0.01095855)
(0.12273328,0.01118448)
(0.12213293,0.01140877)
(0.12153227,0.01163144)
(0.12093131,0.01185249)
(0.12033005,0.01207192)
(0.11972849,0.01228973)
(0.11912664,0.01250594)
(0.11852449,0.01272053)
(0.11792206,0.01293352)
(0.11731933,0.01314491)
(0.11671632,0.01335470)
(0.11611302,0.01356290)
(0.11550945,0.01376951)
(0.11490559,0.01397453)
(0.11430145,0.01417796)
(0.11369704,0.01437981)
(0.11309235,0.01458009)
(0.11248740,0.01477878)
(0.11188217,0.01497591)
(0.11127668,0.01517147)
(0.11067092,0.01536546)
(0.11006490,0.01555789)
(0.10945862,0.01574876)
(0.10885208,0.01593807)
(0.10824528,0.01612583)
(0.10763823,0.01631203)
(0.10703092,0.01649669)
(0.10642337,0.01667981)
(0.10581557,0.01686138)
(0.10520752,0.01704142)
(0.10459923,0.01721991)
(0.10399070,0.01739688)
(0.10338192,0.01757231)
(0.10277291,0.01774622)
(0.10216367,0.01791860)
(0.10155419,0.01808947)
(0.10094448,0.01825881)
(0.10033454,0.01842663)
(0.09972437,0.01859294)
(0.09911397,0.01875774)
(0.09850336,0.01892104)
(0.09789252,0.01908282)
(0.09728147,0.01924311)
(0.09667019,0.01940189)
(0.09605870,0.01955918)
(0.09544700,0.01971497)
(0.09483509,0.01986927)
(0.09422297,0.02002208)
(0.09361064,0.02017340)
(0.09299811,0.02032324)
(0.09238537,0.02047160)
(0.09177244,0.02061848)
(0.09115930,0.02076387)
(0.09054597,0.02090780)
(0.08993244,0.02105025)
(0.08931872,0.02119124)
(0.08870481,0.02133075)
(0.08809071,0.02146881)
(0.08747642,0.02160540)
(0.08686195,0.02174053)
(0.08624730,0.02187420)
(0.08563247,0.02200642)
(0.08501745,0.02213718)
(0.08440226,0.02226650)
(0.08378690,0.02239436)
(0.08317136,0.02252078)
(0.08255565,0.02264576)
(0.08193977,0.02276930)
(0.08132372,0.02289140)
(0.08070751,0.02301206)
(0.08009114,0.02313128)
(0.07947460,0.02324908)
(0.07885791,0.02336545)
(0.07824106,0.02348038)
(0.07762405,0.02359390)
(0.07700689,0.02370599)
(0.07638958,0.02381665)
(0.07577212,0.02392590)
(0.07515451,0.02403374)
(0.07453675,0.02414015)
(0.07391885,0.02424516)
(0.07330081,0.02434876)
(0.07268263,0.02445095)
(0.07206431,0.02455173)
(0.07144586,0.02465111)
(0.07082727,0.02474908)
(0.07020855,0.02484566)
(0.06958969,0.02494084)
(0.06897071,0.02503462)
(0.06835161,0.02512701)
(0.06773238,0.02521801)
(0.06711302,0.02530762)
(0.06649354,0.02539584)
(0.06587395,0.02548267)
(0.06525424,0.02556812)
(0.06463441,0.02565219)
(0.06401447,0.02573488)
(0.06339442,0.02581620)
(0.06277426,0.02589613)
(0.06215399,0.02597470)
(0.06153361,0.02605189)
(0.06091313,0.02612771)
(0.06029255,0.02620216)
(0.05967187,0.02627525)
(0.05905108,0.02634697)
(0.05843021,0.02641733)
(0.05780923,0.02648633)
(0.05718817,0.02655398)
(0.05656701,0.02662026)
(0.05594577,0.02668519)
(0.05532443,0.02674877)
(0.05470302,0.02681099)
(0.05408151,0.02687187)
(0.05345993,0.02693140)
(0.05283826,0.02698958)
(0.05221652,0.02704642)
(0.05159470,0.02710191)
(0.05097281,0.02715607)
(0.05035084,0.02720888)
(0.04972881,0.02726036)
(0.04910670,0.02731051)
(0.04848453,0.02735932)
(0.04786229,0.02740680)
(0.04723998,0.02745295)
(0.04661762,0.02749777)
(0.04599519,0.02754126)
(0.04537271,0.02758343)
(0.04475017,0.02762428)
(0.04412758,0.02766381)
(0.04350493,0.02770201)
(0.04288223,0.02773890)
(0.04225948,0.02777447)
(0.04163669,0.02780873)
(0.04101385,0.02784167)
(0.04039096,0.02787330)
(0.03976804,0.02790362)
(0.03914507,0.02793264)
(0.03852206,0.02796034)
(0.03789902,0.02798675)
(0.03727594,0.02801184)
(0.03665283,0.02803564)
(0.03602969,0.02805814)
(0.03540652,0.02807934)
(0.03478332,0.02809924)
(0.03416009,0.02811785)
(0.03353684,0.02813516)
(0.03291357,0.02815118)
(0.03229027,0.02816591)
(0.03166696,0.02817935)
(0.03104363,0.02819151)
(0.03042028,0.02820237)
(0.02979692,0.02821196)
(0.02917355,0.02822026)
(0.02855017,0.02822728)
(0.02792678,0.02823302)
(0.02730338,0.02823748)
(0.02667997,0.02824067)
(0.02605657,0.02824258)
(0.02543316,0.02824321)
};
\end{scope}\draw[gray!70,line width=.4pt] (0,0) rectangle (.15,.04);
\node[below,font=\scriptsize] at (.01,0) {$-.28$};\node[below,font=\scriptsize] at (.13,0) {$-.16$};
\node[left,font=\scriptsize] at (0,.03) {$ .46$};
\end{scope}
\node[font=\scriptsize] at (.72,.556) {Quartic arc: equal-scale detail};
\node[anchor=north west,align=left,text width=13.2cm,font=\small] at (-.40,-.068) {
\textcolor{boundone}{\rule{12mm}{1pt}}\ (1) $x+\sqrt7\,y=1$, $0\le\theta\le\theta_*$.\\[2pt]
\textcolor{boundtwo}{\rule{12mm}{1pt}}\ (2) $(x^2+y^2)^2=-8x/27$, $\theta_*\le\theta\le2\pi/3$.\\[3pt]
$z_*=(-1+\mathrm{i}\sqrt7)/6$, $|z_*|=\sqrt2/3$, $\theta_*=\arccos(-1/(2\sqrt2))$.};
\end{tikzpicture}
}
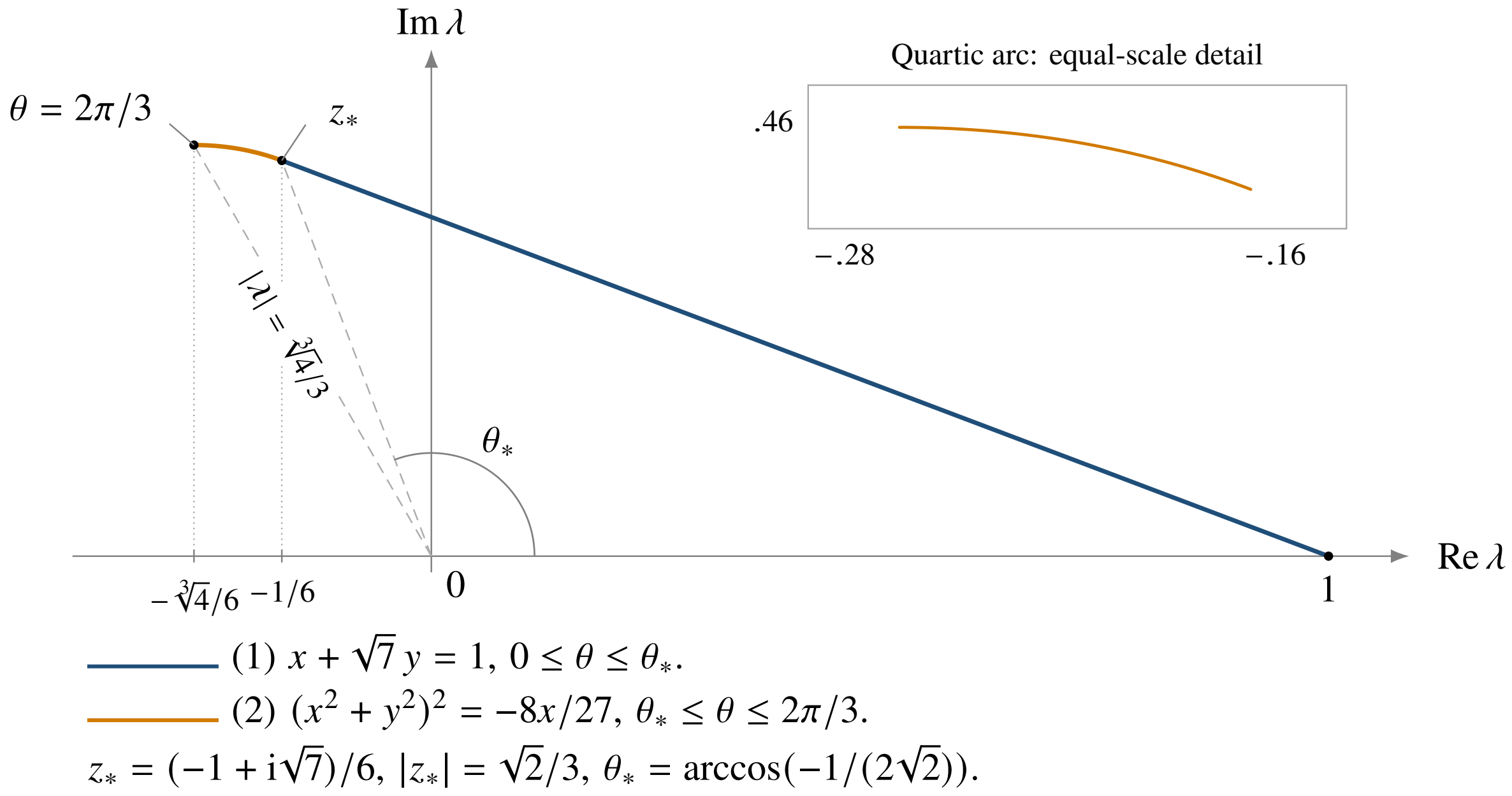
\caption{{The linear and quartic components of the boundary of the eigenvalue region in the upper half-plane,
with $\lambda=x+\ii y$ and $\theta=\arg\lambda$. Their intersection point is $\zstar$,
with argument $\tstar$. The quartic arc ends at argument $2\pi/3$,
where $|\lambda|=\sqrt[3]{4}/3$ and $x=-\sqrt[3]{4}/6$.
The inset enlarges the quartic arc, with equal scales on both axes.}}
\label{fig:linequartic}
\end{boundaryfigure}

\section{General diagonal entries: the left-hand boundary}\label{sec:left}
In this section we still extend the bound of Lemma~\ref{lem:frontier} beyond
zero-diagonal matrices. Simply setting the diagonal to zero is insufficient to guarantee
that the resulting matrix is feasible: in~\eqref{eq:budgets},
removing $e$ can increase $(d-e)_+$. The next lemma removes $e$ while also reducing $d$ or $f$,
and then combines the two feasible results into a zero-diagonal
comparison matrix. This allows us to use
Lemma~\ref{lem:frontier} to obtain bounds for nonreal eigenvalues
of the original matrix. The argument compares coefficients
of characteristic polynomials without asserting that these
operations preserve the eigenvalues.

\begin{lemma}\label{lem:erase}
Suppose $B\in\Qcal$ has a nonreal eigenvalue $\lambda=x+\ii y$ with
$x\le-1/3$. Set
\[
 r_0=-2x,\qquad
 p_0=r_0^2-|\lambda|^2,\qquad q_0=r_0|\lambda|^2.
\]
There is a zero-diagonal $C\in\Qcal$ for which
$p(C)\ge p_0$ and $q(C)\ge q_0$.
\end{lemma}
\begin{proof}
Let us denote the Perron root of $B$ as $r=r_0+\tau\le1$, where
\begin{equation}\label{eq:smallloops}
 r_0\ge2/3,\qquad 0\le\tau\le1/3,\qquad
 |\lambda|^2\ge r_0^2/4\ge1/9\ge\tau^2.
\end{equation}
With the entries of $B$ denoted as in
Section~\ref{sec:dominance}, consider
\[
 C_D=\smallmat{0&b&c\\\pos{d-e}&0&f\\g&h&0},\qquad
 C_F=\smallmat{0&b&c\\d&0&\pos{f-e}\\g&h&0}.
\]
For $C_D$, we have
\[
\Phi(C_D)=\max\{b,c+f\}+\max\{h,g+\pos{d-e}\}
\le\Phi(\widetilde B)\le1
\]
by~\eqref{eq:budgets}. Hence $C_D$ is feasible by Proposition~\ref{prop:lift}. Order reversal proves feasibility of $C_F$.

Put $X=c(h-g)$ and $Y=g(b-c)$. We claim that
$t=1/3$ or $t=2/3$ satisfies
\begin{equation}\label{eq:mixbudget}
 tX+(1-t)Y\le1/12.
\end{equation}
If $\min\{X,Y\}\le0$, then
\[
 \min\{2X+Y,X+2Y\}\le\max\{X,Y\}
 \le\max\{ch,bg\}\le1/4,
\]
where the last inequality follows from~\eqref{eq:pairs}.

If $X,Y>0$, the arithmetic--geometric mean inequality gives
\[
 2\sqrt X\le c+h-g,\qquad 2\sqrt Y\le g+b-c.
\]
Hence $\sqrt X+\sqrt Y\le(b+h)/2\le1/2$, and
\[
 \min\{2X+Y,X+2Y\}=X+Y+\min\{X,Y\}
 \le(\sqrt X+\sqrt Y)^2\le1/4.
\]
Dividing by three proves~\eqref{eq:mixbudget}.

Choose such a $t$ and set $C=tC_D+(1-t)C_F$. Since $\mathcal{B}$ is convex, $C \in \mathcal{B}$. The discrepancies between $B$ and $C$ in the entries
corresponding to $d$ and $f$ are at most $te$ and
$(1-t)e$, respectively. Both ${p(C)}$ and ${q(C)}$ depend linearly on these
two entries. By~\eqref{eq:mixbudget} and~\eqref{eq:smallloops},
the chosen $t$ satisfies
\[
tX+(1-t)Y\le\frac1{12}<\frac19\le |\lambda|^2.
\] Since $t,1-t\le2/3$, $b+h\le1$, and $r_0\ge2/3$,
\begin{align*}
 p(C)&\ge p(B)-e\{tb+(1-t)h\}\ge p(B)-r_0e,\\
 q(C)&\ge q(B)-e\{tch+(1-t)bg\}\\
     &=q(B)-e\{cg+tX+(1-t)Y\}\ge q(B)-e(cg+|\lambda|^2).
\end{align*}
Using $r=r_0+\tau$, $p_0=r_0^2-|\lambda|^2$, and $q_0=r_0|\lambda|^2$,
comparison of~\eqref{eq:coefficients}
and~\eqref{eq:spectralcoeff} gives
\[
 p(B)-p_0=r_0\tau+ae+ai+ei,\qquad q_0=\delta-\tau |\lambda|^2.
\]
Consequently,
\[
 p(C)-p_0\ge r_0(\tau-e)+ae+ai+ei\ge0,
\]
and
\[
 q(C)-q_0\ge(a+i)|\lambda|^2-aei+a\,fh+i\,bd\ge0.
\]
For the final inequality, $aei\le a\tau^2\le a|\lambda|^2$.
\end{proof}

\begin{proposition}\label{prop:left}
For any feasible nonreal eigenvalue $\lambda={|\lambda|}e^{\ii\theta}$ with
$2\pi/3\le\theta<\pi$, put
\begin{equation}\label{eq:polarcoeff}
 p_0=(4\cos^2\theta-1){|\lambda|}^2,\qquad q_0=-2\cos\theta\,{|\lambda|}^3.
\end{equation}
Then $0\le p_0\le1/2$ and $q_0\le Q(p_0)$, where $Q$ is given by~\eqref{eq:Qbranches}.
\end{proposition}
\begin{proof}
{Writing $\lambda=x+\ii y$, set} $r_0=-2{x}>0$. Then $p_0=r_0^2-|\lambda|^2\ge0$,
and $\sigma=-p_0-r_0\tau\le0$. Thus~\eqref{eq:unshifted} gives
$q_0=r_0|\lambda|^2\le\delta\le4/27$.

If $r_0\ge2/3$, Lemma~\ref{lem:erase} and~\eqref{eq:cyclebounds} give
\[
 p_0\le p(C)\le1/2,\qquad
 q_0\le q(C)\le Q(p(C))\le Q(p_0).
\]
The last inequality holds because $Q$ is nonincreasing.

If $r_0\le2/3$, then $|\lambda|^2\ge r_0^2/4$, and hence
$p_0\le3r_0^2/4\le1/3$. For $p_0\le2/9$ the bound
$q_0\le4/27=Q(p_0)$ already suffices.
For $2/9<p_0\le1/3$, the functions in~\eqref{eq:FG} satisfy
$F(2/3)=4/27$ and $G_{p_0}(2/3)=8/27-2p_0/3<F(2/3)$.
Evaluating their minimum at $u=2/3$ therefore gives
\[
 Q(p_0)\ge G_{p_0}(2/3)=\frac8{27}-\frac23p_0.
\]
Since $p_0=r_0^2-|\lambda|^2$,
\[
 \frac8{27}-\frac23p_0-q_0
 =\left(\frac23-r_0\right)
  \left(\frac49+\frac23r_0+|\lambda|^2\right)\ge0.
\]
This proves the result in both cases.
\end{proof}

Figure~\ref{fig:leftbound} shows the three arcs of the boundary of the eigenvalue region corresponding to the bound in Proposition~\ref{prop:left}.

\begin{boundaryfigure}
\centering
\resizebox{\textwidth}{!}{\input{figures/grens_3_drie_delen.tikz}}
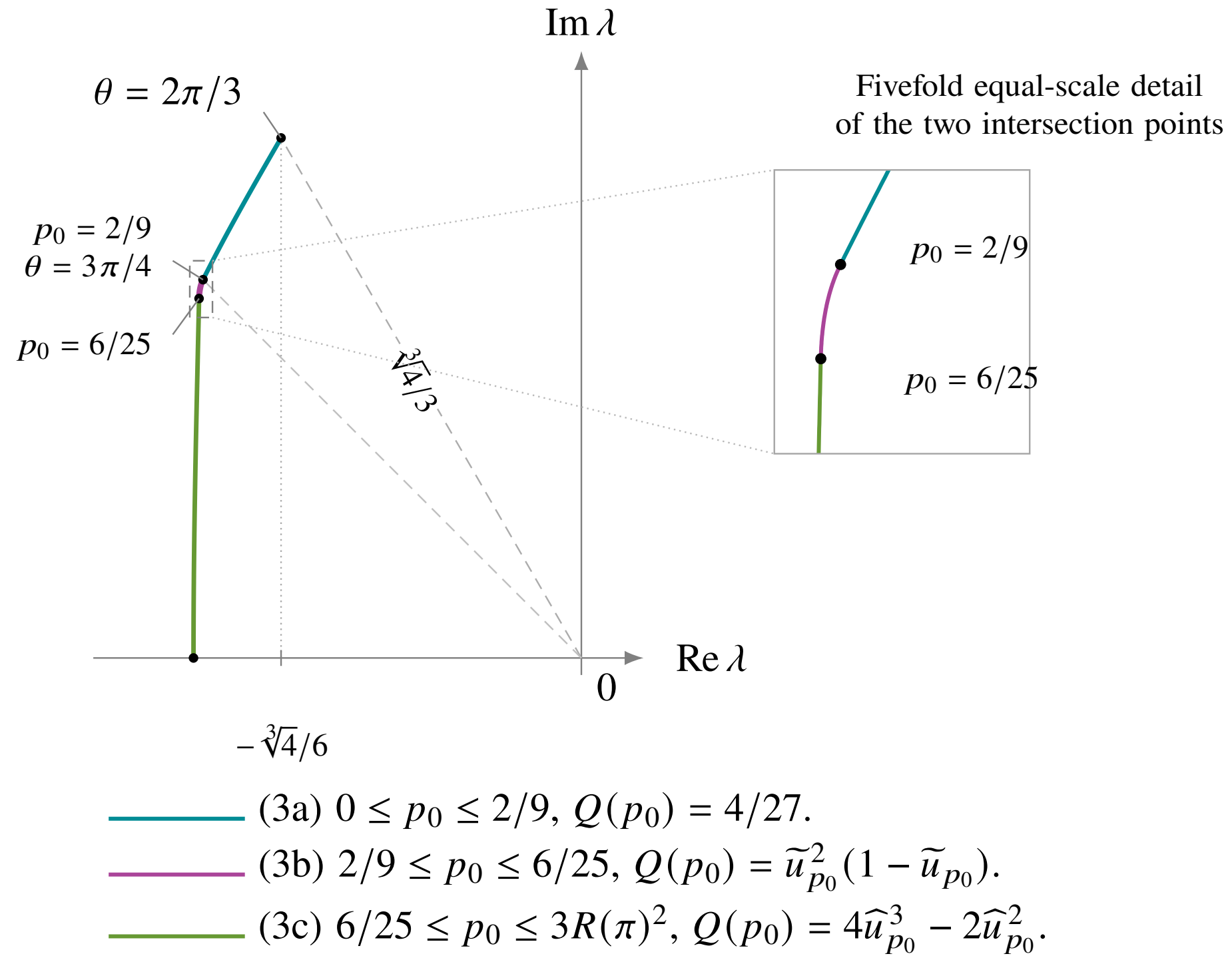
\caption{{The three components of the left-hand boundary $q_0=Q(p_0)$
in the upper half-plane, where $p_0=3x^2-y^2$ and $q_0=-2x(x^2+y^2)$.
The intersection points correspond to $p_0=2/9$ and $p_0=6/25$.
The parameters $\widetilde u_{p_0}$ and $\widehat u_{p_0}$ in the legend
are those defined in Lemma~\ref{lem:frontier}, with $p=p_0$.
The endpoint at argument $2\pi/3$ has modulus $\sqrt[3]{4}/3$
and real coordinate $-\sqrt[3]{4}/6$.
At the negative real endpoint $-R(\pi)$, with $R$ defined
in~\eqref{eq:radius}, we have $p_0=3R(\pi)^2$ and $q_0=2R(\pi)^3$.
This gives the exact upper limit in (3c) and the double-root condition
$4p_0^3=27Q(p_0)^2$.
The inset resolves the short middle component. The curve approaches
the real axis; the lower components follow by conjugation.}}
\label{fig:leftbound}
\end{boundaryfigure}

\section{{Feasible and realizing matrices}}\label{sec:realization}
\subsection{{Realizing the nonreal boundary points}}

The dominance matrices that have eigenvalues realizing the boundary of the eigenvalue region have the common form
\[
 B(a,b,g,h)=\smallmat{a&b&0\\1-b-g&0&b\\g&h&0}.
\]
Taking $\alpha^T=(0,1-b-h,h,b)$ in~\eqref{eq:alllifts} gives
the explicit realizing monotone stochastic matrix
\begin{equation}\label{eq:explicitlift}
 M(a,b,g,h)=
 \smallmat{a+1-b&b-a&0&0\\1-b&0&b&0\\g&1-b-g&0&b\\0&1-b-h&h&b},
 \quad
 \begin{gathered}
 0\le b\le1,\quad 0\le a\le b,\\
 0\le g,h\le1-b.
 \end{gathered}
\end{equation}
Its entries are nonnegative and each row sums to one. The cumulative
differences of successive rows are the rows of $B(a,b,g,h)$,
so it is monotone and has the required dominance matrix.

For $2\pi/3\le\theta\le\pi$, let $\lambda=|\lambda|e^{\ii\theta}$
with $|\lambda|>0$, and define $p_0,q_0$ by~\eqref{eq:polarcoeff}.
Suppose $0\le p_0\le1/2$ and $q_0=Q(p_0)$. Then Lemma~\ref{lem:frontier}
gives a feasible zero-diagonal matrix with characteristic polynomial

\[
 {-z^3+p_0z+q_0=(r_0-z)}(z^2+r_0z+{|\lambda|}^2),
 \qquad r_0=-2{|\lambda|}\cos\theta.
\]
The quadratic roots are ${|\lambda|}e^{\pm\ii\theta}$.

At $\theta=\pi$, they coincide at $-|\lambda|$.
For the matrices in~\eqref{eq:B0}, the choice $a=0$, $b=u$
in~\eqref{eq:explicitlift} gives a realizing monotone stochastic matrix.

For $\tstar\le\theta\le2\pi/3$, put
{$v=-\cos\theta$. Then $|\lambda|=(8v/27)^{1/3}$. Define}
\[
 r=\frac{{|\lambda|}}{2v},\qquad
 a=r-2{|\lambda|}v=\frac13(v^{-2/3}-4v^{4/3}).
\]
As $v$ increases from $1/(2\sqrt2)$ to $1/2$, $a$ decreases from
$1/3$ to zero. The feasible matrix
\begin{equation}\label{eq:Ba}
 B(a)=\smallmat{a&2/3&0\\0&0&2/3\\1/3&0&0}
 \end{equation}
has polynomial ${-z^3+az^2+4/27}$. Its roots are
$r,{|\lambda|}e^{\pm\ii\theta}$: their sum is $a$, {the sum of their pairwise products is}
${|\lambda|}^2-2r{|\lambda|}v=0$, and their product is $r{|\lambda|}^2=4/27$.
Thus this family realizes the entire quartic arc.

For~\eqref{eq:Ba}, choose $b=2/3$, $g=1/3$, and $h=0$.

At $a=1/3$, the conjugate pair is $\zstar,\bar\zstar$.
The feasible matrices
\[
 (1-s)I_3+sB(1/3),\qquad 0\le s\le1,
\]
have eigenvalues $1-s+s\zstar$ and its conjugate. They realize the straight
segments from $1$ to $\zstar$ and $\bar\zstar$.
For the upper segment,
\[
 x_s=1-7s/6,\qquad y_s=\sqrt7\,s/6,
 \qquad x_s+\sqrt7 y_s=1.
\]
Its angle increases strictly, since
$(x_sy'_s-y_sx'_s)/|x_s+\ii y_s|^2=\sqrt7/(6|x_s+\ii y_s|^2)>0$.
It therefore meets each ray between angles zero and $\tstar$ once.

For $M=M(1/3,2/3,1/3,0)$, mixing with $I_4$ lifts the identity mixtures used
for the straight segments, because
\[
 D((1-s)I_4+sM)=(1-s)I_3+sD(M).
\]

\subsection{Realizing the real eigenvalue region}
The aim of this section is to find the real eigenvalue region in which all possible real eigenvalues of all feasible $B \in \mathcal{B}$ are situated. Let $\lambda<0$ be an eigenvalue and choose
a nonzero real eigenvector $w$. Then $w$ has both positive and negative
components: multiplication of the nonnegative matrix $B$ by a nonzero
nonnegative vector cannot yield a negative multiple of
that vector. With only three coordinates, one of the two signs occurs once.
Changing the overall sign of $w$ if necessary, write
\[
 w_j=m>0,\qquad w_k=-p_k\le0\quad(k\ne j).
\]
The component equations give
\[
 -\lambda m=\sum_{k\ne j}B_{jk}p_k-B_{jj}m
       \le\sum_{k\ne j}B_{jk}p_k,
 \qquad
 -\lambda p_k=B_{kj}m-\sum_{\ell\ne j}B_{k\ell}p_\ell
       \le B_{kj}m.
\]
Multiplying the first inequality by $-\lambda>0$ and using the second
in each summand gives
\[
 \lambda^2\le\sum_{k\ne j}B_{jk}B_{kj}\le\tfrac12.
\]
For the last step,~\eqref{eq:pairs} gives each of the two products at
most $1/4$. The nonnegative diagonal terms have been included and
then discarded only in the indicated inequalities. This proves
$\lambda\ge-1/\sqrt2$.

The endpoint is realized by
\[
 B=\frac12\smallmat{0&1&0\\1&0&1\\0&1&0},\qquad
 M=\frac12\smallmat{1&1&0&0\\1&0&1&0\\0&1&0&1\\0&0&1&1}.
\]
The matrix $M$ corresponds to the parameter choice $(a,b,g,h)=(0,1/2,0,1/2)$
in~\eqref{eq:explicitlift}. Moreover,
$B(1,-\sqrt2,1)^T=-(1/\sqrt2)(1,-\sqrt2,1)^T$.
The matrices $(1-t)I_4+tM$, $0\le t\le1$, have the eigenvalue
$1-t(1+1/\sqrt2)$ and therefore realize the whole interval
$[-1/\sqrt2,1]$.

\section{{The complete eigenvalue region}}\label{sec:region}

We now combine the bounds and realizing matrices from
Sections~\ref{sec:quartic}--\ref{sec:realization} into a description of the complete eigenvalue region.

For $2\pi/3\le\theta\le\pi$, let $r_c(\theta)$ be the unique positive
solution of
\begin{equation}\label{eq:implicitradius}
 -2\cos\theta\,t^3=Q\bigl((4\cos^2\theta-1)t^2\bigr),
 \qquad (4\cos^2\theta-1)t^2\le\tfrac12.
\end{equation}
Define the radius function $R$ by
\begin{equation}\label{eq:radius}
 R(\theta)=
 \begin{cases}
 (\cos\theta+\sqrt7\sin\theta)^{-1},&0\le\theta\le\tstar,\\[2pt]
 (-8\cos\theta/27)^{1/3},&\tstar\le\theta\le2\pi/3,\\[2pt]
 r_c(\theta),&2\pi/3\le\theta\le\pi.
 \end{cases}
\end{equation}
The existence, uniqueness, and continuity used here are proved below. The value $R(\pi)$ is the limit of the
nonreal boundary on the negative real axis. The full negative real extent
was determined in Section~\ref{sec:realization}.

\begin{theorem}\label{thm:region}
{Equation~\eqref{eq:implicitradius} has a unique positive solution for every $2\pi/3\le\theta\le\pi$, and the function $R$ in~\eqref{eq:radius} is positive and continuous.} Let $K=\{te^{\ii\theta}:-\pi\le\theta\le\pi,\ 0\le t\le R(|\theta|)\}$.
Then
\begin{align}
 \Xi_4&=K\cup[-1/\sqrt2,-R(\pi)],\label{eq:region}\\
 \partial\Xi_4&=\{R(|\theta|)e^{\ii\theta}:-\pi\le\theta\le\pi\}
              \cup[-1/\sqrt2,-R(\pi)].\label{eq:boundary}
\end{align}
In particular, $\Xi_4\cap\mathbb R=[-1/\sqrt2,1]$.
\end{theorem}

\begin{proof}
We first prove that the radius function $R$ is well defined,
positive, and continuous. For $2\pi/3<\theta\le\pi$, put $A=4\cos^2\theta-1>0$ and
$b_\theta=-2\cos\theta>0$. Equation~\eqref{eq:implicitradius} is
$b_\theta t^3=Q(At^2)$ for $0\le t\le(2A)^{-1/2}$.
Its left side is strictly increasing, and its right side is nonincreasing.
At zero the left side is smaller; at the other endpoint it is larger,
because $Q(1/2)=0$. Continuity gives precisely one positive solution.
At $\theta=2\pi/3$, the equation is simply $t^3=4/27$.
All these solutions satisfy $0<t\le{\frac{\sqrt[3]{4}}3}$.
For a convergent sequence of angles, the argument of $Q$ remains in
$[0,1/2]$ in the limit, so any subsequential limit of the radii solves
the limiting equation; zero cannot solve it because
$Q(0)>0$. Uniqueness then gives continuity.
The three formulas in~\eqref{eq:radius} agree at the intersection points:
\[
 R(0)=1,\qquad R(\tstar)=\sqrt2/3,\qquad R(2\pi/3)={\frac{\sqrt[3]{4}}3}.
\]
Thus $R$ is continuous and positive throughout $[0,\pi]$.

We now combine the bounds and realizations to determine
the complete eigenvalue region and its boundary. By~\cite[Theorem~6]{star}, $\Xi_4$ is also star-convex about
the origin:
\begin{equation}\label{eq:star}
 \lambda\in\Xi_4\quad\Longrightarrow\quad
 t\lambda\in\Xi_4\qquad(0\le t\le1).
\end{equation}
Thus, it suffices to determine how far the eigenvalue region extends along each ray and construct a matrix realizing the endpoint.

For $2\pi/3\le\theta\le\pi$, equation~\eqref{eq:implicitradius}
ensures that $\lambda=R(\theta)e^{\ii\theta}$ satisfies the conditions
$0\le p_0\le1/2$ and $q_0=Q(p_0)$ used in Section~\ref{sec:realization}.
The construction there therefore realizes every endpoint in this sector.

Lemma~\ref{lem:quartic} and Proposition~\ref{prop:left} exclude every
nonreal eigenvalue beyond the corresponding radius in~\eqref{eq:radius}.
Every radial endpoint has been realized. The star-convexity
property~\eqref{eq:star} supplies all segments from these endpoints to
the origin. Conjugation and the real-interval argument then give
\eqref{eq:region}.

Because $R$ is continuous and positive, the boundary of the eigenvalue region $K$ is its radial graph: points with smaller radius are interior and a radial
increase beyond $R$ results in a complex number outside $K$. At $\theta=\pi$,
\eqref{eq:implicitradius} gives $3R(\pi)^2\le1/2$, so
$R(\pi)<1/\sqrt2$. The additional real segment has empty interior
and lies outside $K$ except at its right endpoint. Each of its points
is approached by points outside $\Xi_4$; it adds precisely that segment
to the boundary of the eigenvalue region. This proves~\eqref{eq:boundary}.

\end{proof}

Figure~\ref{fig:region} combines the boundary pieces of
Figures~\ref{fig:linequartic} and~\ref{fig:leftbound} and their complex conjugates.
The extra real segment ends at $-1/\sqrt2\approx-0.70711$, whereas the endpoint
of the nonreal boundary is $-R(\pi)$.

\begin{boundaryfigure}
\centering
\resizebox{\textwidth}{!}{\input{figures/volledige_regio.tikz}}
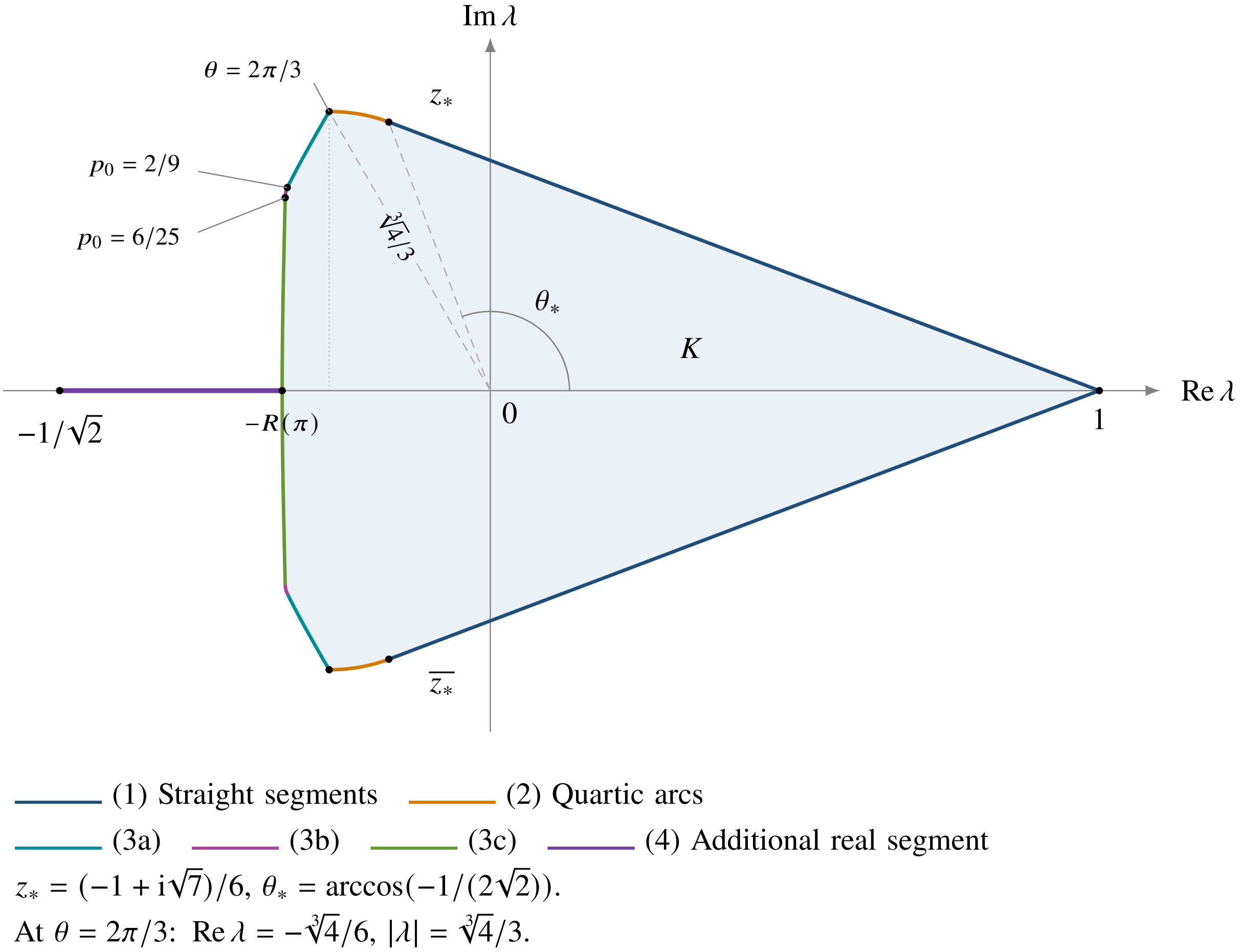
\caption{{The complete eigenvalue region $\Xi_4$.
The shaded  region is the eigenvalue region $K$. The coloured nonreal boundary components
combine those in Figures~\ref{fig:linequartic} and~\ref{fig:leftbound}
and their complex conjugates. The additional real segment extends
from $-R(\pi)$ to $-1/\sqrt2$. The same colours identify the same
boundary components throughout the paper; both axes use the same scale.}}
\label{fig:region}
\end{boundaryfigure}

\section{{Discussion and further research}}\label{sec:discussion}
The dominance matrix reduces the four-state problem to a constrained
nonnegative matrix of order three. The feasibility constraint in
Proposition~\ref{prop:lift} is essential:
nonnegativity alone does not result in the eigenvalue region for monotone stochastic matrices.
For zero-diagonal dominance matrices, the two sums of cycle products
${p(B)}$ and ${q(B)}$ satisfy the sharp bound ${q(B)\le Q(p(B))}$
in~\eqref{eq:cyclebounds}. Scalar shifts and feasible zero-diagonal comparisons account for
general diagonal entries. These bounds, the explicit realizing matrices,
and the established star-convexity theorem together determine $\Xi_4$.
The separate real segment shows why the negative real endpoint must be
computed independently of the limit of the nonreal boundary.

The graph representation in Figure~\ref{fig:graph} helps organize the
coefficient calculations. The graph has three vertices, since $B$ is a $3\times3$ matrix.
The edge from $j$ to $k$ has weight $B_{jk}$.
Diagonal entries correspond to loops. This graph is related to the dominance matrix;
its edge weights need not be transition probabilities.
The graph provides intuition for the products in the determinant.

The symmetrization in the proof of Lemma~\ref{lem:shift}
gives a further interpretation. Symmetrization preserves all two-cycle products and changes the determinant
by $(\sqrt{C_+}-\sqrt{C_-})^2$. In particular, if $C_+=C_-$,
then $B$ and the symmetric matrix $S+\mu I_3$ have the same
characteristic polynomial, so all eigenvalues of $B$ are real. Here $S$ and $\mu$ are as in the proof of
Lemma~\ref{lem:shift}.

A natural direction for further research is to investigate
the eigenvalue regions for monotone stochastic matrices of
order $n\ge5$. The dominance matrix reduction then leads to
nonnegative matrices of order $n-1$. Extending the present
approach would require sharp bounds derived from their
feasibility constraints, together with constructions
realizing the resulting boundary. Further research could also investigate whether structural properties of the weighted directed graphs associated with dominance matrices can be used to derive feasibility conditions and bounds on the eigenvalue regions.

\iffalse
Table~\ref{tab:strategy} summarizes the role of the diagonal assumptions in these arguments.

\begin{table}[htbp]
\centering\small
\caption{{The role of the diagonal entries of the dominance matrix $B$.}}
\label{tab:strategy}
\begin{tabular}{@{}>{\raggedright\arraybackslash}p{.25\textwidth}
>{\raggedright\arraybackslash}p{.29\textwidth}
>{\raggedright\arraybackslash}p{.39\textwidth}@{}}
\toprule
Step & Diagonal condition & Purpose\\
\midrule
Feasibility, Section~\ref{sec:dominance}
& General; auxiliary \mbox{$a=i=0$}
& Obtain constraints on the entries of every feasible $B$.\\[4pt]
Cycle bound, Section~\ref{sec:cycles}
& $a=e=i=0$
& Determine $q\le Q(p)$ and its equality cases.\\[4pt]
Quartic and line, Section~\ref{sec:quartic}
& No zero-diagonal assumption
& Shift to make the {linear coefficient} zero. The shifted diagonal can be nonzero.\\[4pt]
Left-hand bound, Section~\ref{sec:left}
& General $B$, compared with new zero-diagonal matrices
& Transfer the cycle bound to general diagonal entries.\\[4pt]
Real eigenvalues, Section~\ref{sec:realization}
& No zero-diagonal assumption
& Prove the lower bound $-1/\sqrt2$ and realize it.\\
\bottomrule
\end{tabular}
\end{table}
\fi


\begin{thebibliography}{99}
\setlength{\itemsep}{2pt}
\bibitem{karpelevich}
F. I. Karpelevich,
On the characteristic roots of matrices with nonnegative elements,
\emph{Izvestiya Akademii Nauk SSSR, Seriya Matematicheskaya}
\textbf{15} (1951), 361--383 (in Russian).
\href{https://www.mathnet.ru/eng/im3317}{Math-Net.Ru: im3317}.

\bibitem{verbeken_ginis_2026}
B. F. Verbeken and V. Ginis,
A proof of the Karpelevi\v{c} theorem via invariant polygons,
\href{https://arxiv.org/abs/2609.26058}{arXiv:2609.26058} (2026).

\bibitem{loewy_london}
{R. Loewy and D. London,
A note on an inverse problem for nonnegative matrices,
\emph{Linear and Multilinear Algebra} \textbf{6} (1978), 83--90.
\href{https://doi.org/10.1080/03081087808817226}{doi:10.1080/03081087808817226}.}

\bibitem{johnson_paparella}
{C. R. Johnson and P. Paparella,
Perron similarities and the nonnegative inverse eigenvalue problem,
\emph{Transactions of the American Mathematical Society}
\textbf{378} (2025), 8361--8389.
\href{https://doi.org/10.1090/tran/9596}{doi:10.1090/tran/9596}.}

\bibitem{mashreghi_rivard}
{J. Mashreghi and R. Rivard,
On a conjecture about the eigenvalues of doubly stochastic matrices,
\emph{Linear and Multilinear Algebra} \textbf{55} (2007), 491--498.
\href{https://doi.org/10.1080/03081080600899296}{doi:10.1080/03081080600899296}.}

\bibitem{tridiagonal2026}
{B. Vagenende, B. Verbeken, and M.-A. Guerry,
Nonnegativity of the second largest eigenvalue of $4\times4$
tridiagonal stochastic matrices,
\emph{Mathematics} \textbf{14} (2026), article 4268.
\href{https://doi.org/10.3390/math14224268}{doi:10.3390/math14224268}.}

\bibitem{kirkland}
{S. Kirkland,
An eigenvalue region for Leslie matrices,
\emph{SIAM Journal on Matrix Analysis and Applications}
\textbf{13} (1992), 507--529.
\href{https://doi.org/10.1137/0613033}{doi:10.1137/0613033}.}

\bibitem{daley}
D. J. Daley,
Stochastically monotone Markov chains,
\emph{Zeitschrift f\"ur Wahrscheinlichkeitstheorie und Verwandte Gebiete}
\textbf{10} (1968), 305--317.
\href{https://doi.org/10.1007/BF00531852}{doi:10.1007/BF00531852}.

\bibitem{conlisk}
{J. Conlisk,
Monotone mobility matrices,
\emph{The Journal of Mathematical Sociology} \textbf{15} (1990), 173--191.
\href{https://doi.org/10.1080/0022250X.1990.9990068}
{doi:10.1080/0022250X.1990.9990068}.}

\bibitem{jarrow}
{R. A. Jarrow, D. Lando, and S. M. Turnbull,
A Markov model for the term structure of credit risk spreads,
\emph{The Review of Financial Studies} \textbf{10} (1997), 481--523.
\href{https://doi.org/10.1093/rfs/10.2.481}{doi:10.1093/rfs/10.2.481}.}

\bibitem{baake}
M. Baake and J. Sumner,
On equal-input and monotone Markov matrices,
\emph{Advances in Applied Probability} \textbf{54} (2022), 460--492.
\href{https://doi.org/10.1017/apr.2021.39}{doi:10.1017/apr.2021.39}.

\bibitem{guerry_roots}
{M.-A. Guerry,
On monotone Markov chains and properties of monotone matrix roots,
\emph{Special Matrices} \textbf{11} (2022), article 20220172.
\href{https://doi.org/10.1515/spma-2022-0172}{doi:10.1515/spma-2022-0172}.}

\bibitem{regions}
B. Vagenende, B. Verbeken, and M.-A. Guerry,
Eigenvalue regions and realizing monotone stochastic matrices,
\emph{Electronic Journal of Linear Algebra} \textbf{42} (2026), 387--398.
\href{https://doi.org/10.13001/ela.2026.10159}{doi:10.13001/ela.2026.10159}.

\bibitem{star}
B. Vagenende, B. Verbeken, and M.-A. Guerry,
Star-convexity of the eigenvalue regions for stochastic matrices and certain subclasses,
\emph{Mathematics} \textbf{13} (2025), article 2038.
\href{https://doi.org/10.3390/math13122038}{doi:10.3390/math13122038}.

\bibitem{flanders}
H. Flanders,
Elementary divisors of $AB$ and $BA$,
\emph{Proceedings of the American Mathematical Society}
\textbf{2} (1951), 871--874.
\href{https://doi.org/10.1090/S0002-9939-1951-0044493-X}
{doi:10.1090/S0002-9939-1951-0044493-X}.
\end{thebibliography}
\end{document}